\documentclass[11pt,a4paper,reqno]{amsart}
\usepackage[T1]{fontenc}
\usepackage[utf8]{inputenc}
\usepackage{lmodern}
\usepackage{amsmath,amssymb,mathtools}
\usepackage[hmargin=27mm,vmargin=25mm,headheight=14pt]{geometry}
\usepackage{microtype}
\usepackage[colorlinks=true,linkcolor=blue,citecolor=blue,urlcolor=blue]{hyperref}
\hypersetup{pdftitle={The parabolic Lane–Emden conjecture for n ≥ 6},
  pdfauthor={Yuxia Guo, Shaolong Peng, Wenjun Wang, Tingfeng Yuan},
  pdfsubject={Positive classical solutions of the parabolic Lane–Emden system},
  bookmarksnumbered=true}
\numberwithin{equation}{section}
\newtheorem{theorem}{Theorem}[section]
\newtheorem{lemma}{Lemma}[section]
\newtheorem{corollary}[lemma]{Corollary}
\newtheorem{proposition}{Proposition}[section]
\theoremstyle{remark}
\newtheorem{remark}{Remark}[section]
\newcommand{\R}{\mathbb R}
\newcommand{\Z}{\mathbb Z}
\newcommand{\dd}{\,\mathrm{d}}
\DeclareMathOperator{\Div}{div}
\DeclareMathOperator{\dist}{dist}
\allowdisplaybreaks[2]
\title[The parabolic Lane--Emden conjecture for $n\ge6$]{The parabolic Lane--Emden conjecture for $n\ge6$}
\author{Yuxia Guo}
\author{Shaolong Peng}
\author{Wenjun Wang}
\author{Tingfeng Yuan}
\address[Yuxia Guo, Wenjun Wang and Tingfeng Yuan]{Department of Mathematical Sciences, Tsinghua University, Beijing, P.~R. China}
\email[Yuxia Guo]{yguo@mail.tsinghua.edu.cn}
\email[Wenjun Wang]{wangwenj25@mails.tsinghua.edu.cn}
\email[Tingfeng Yuan]{ytf22@mails.tsinghua.edu.cn}
\address[Shaolong Peng]{School of Mathematical Sciences, Beihang University, Beijing 100191, P.~R. China}
\email[Shaolong Peng]{slpeng@amss.ac.cn}
\date{}
\thanks{\textit{Corresponding author.} Wenjun Wang (\href{mailto:wangwenj25@mails.tsinghua.edu.cn}{wangwenj25@mails.tsinghua.edu.cn}).}

\begin{document}
\begin{abstract}
In this paper, we prove that the following parabolic Lane--Emden system
\begin{align*}
    \begin{cases}
        u_t-\Delta u=v^p,\\
        v_t-\Delta v=u^q
    \end{cases} \qquad (x,t)\in\R^n\times\R
\end{align*}
has no positive classical solution if $n\ge1$, $p,q>0$, $pq>1$, $\min\{p,q\}\le2$, and
\begin{align*}
    \frac{1}{p+1} + \frac{1}{q+1} > \frac{n-2}{n} .
\end{align*}
The proof is based on a new energy identity and the elliptic Liouville theorem for the Lane--Emden system. In particular, for $n\ge6$, the subcritical inequality immediately implies $\min\{p,q\}<2$, which proves the parabolic Lane--Emden conjecture in these dimensions. Furthermore, our theorem is optimal for $n\ge6$ in the sense that there is a positive classical solution when $pq=1$ or $1/(p+1)+1/(q+1)\le(n-2)/n$.
\end{abstract}
\maketitle
\setlength{\abovedisplayskip}{4.5pt plus 2pt minus 2pt}
\setlength{\belowdisplayskip}{4.5pt plus 2pt minus 2pt}
\setlength{\belowdisplayshortskip}{3pt plus 1pt minus 1pt}

\section{Introduction}\label{sec:intro}
\subsection{Background}\label{sec:background}
A positive harmonic function on $\R^n$ is constant \cite[Theorem~3.1]{abr}. For the scalar equation associated with the stellar models of Lane~\cite{lane} and Emden~\cite{emden},
\begin{align*}
    -\Delta u=u^p\quad\text{in }\R^n,\qquad u>0,\quad p>1,
\end{align*}
the threshold for existence is the critical Sobolev exponent
\begin{align*}
    p_S(n)=\begin{cases}
        +\infty,&n=1,2,\\[2pt]
        (n+2)/(n-2),&n\ge3 .
    \end{cases}
\end{align*}
For $n\ge3$, Gidas and Spruck~\cite{gs} proved nonexistence for $1<p<p_S(n)$. At $p=p_S(n)$, Caffarelli, Gidas and Spruck~\cite{cgs} showed that any positive solution is of the form
\begin{align*}
    u(x)=\left(\frac{\sqrt{n(n-2)}\,\lambda} {1+\lambda^2|x-x_0|^2}\right)^{(n-2)/2}
\end{align*}
for some $x_0\in\R^n$ and $\lambda>0$.

For the corresponding heat equation
\begin{align*}
    u_t-\Delta u=u^p,\qquad x\in\R^n,\quad p>1,
\end{align*}
Fujita~\cite{fujita} proved that nontrivial nonnegative solutions of the Cauchy problem blow up in finite time if $1<p<1+2/n$. Adapting the local integral gradient estimates of Gidas and Spruck~\cite{gs}, Bidaut-V\'eron~\cite{bv} proved the nonexistence of positive classical solutions in $\R^n\times\R$ for $1<p<p_B(n)$, where
\begin{align*}
    p_B(n)=\begin{cases}
        +\infty,&n=1,\\[2pt]
        n(n+2)/(n-1)^2,&n\ge2 .
    \end{cases}
\end{align*}
For $n\ge2$, $p_B(n)<p_S(n)$. In the radial case, Pol\'a\v{c}ik and Quittner~\cite{pqrad} proved that the heat equation has no bounded positive classical solution in $\R^n\times\R$ for $1<p<p_S(n)$.

In 2007, Pol\'a\v{c}ik, Quittner and Souplet derived local estimates from Liouville theorems for elliptic equations and systems~\cite{pqsell} and for parabolic equations~\cite{pqs}. Let $p>1$. By \cite[Remarks 3.4(a), (e)]{pqs}, the nonexistence of positive solutions of $u_t-\Delta u=u^p$ in $\R^n\times\R$ is equivalent to the universal estimate
\begin{align*}
    u(x,t)\le C(n,p)\, \dist\bigl((x,t),\partial O\bigr)^{-2/(p-1)} \qquad ((x,t)\in O)
\end{align*}
for any open $O\subsetneq\R^n\times\R$ and any nonnegative classical solution $u$ in $O$, with $C$ independent of $O$ and $u$. For $E\subset\R^n\times\R$ and $F\subset\R^n$, we set
\begin{align*}
    \dist((x,t),E)=\inf_{(y,s)\in E}\bigl(|x-y|+|t-s|^{1/2}\bigr),\qquad \dist(x,F)=\inf_{y\in F}|x-y| .
\end{align*}
If the estimate fails, the doubling argument and rescaling yield a bounded positive solution in $\R^n\times\R$. Conversely, a solution in $\R^n\times\R$ satisfies the estimate on $\R^n\times(t-R^2,t+R^2)$ for any $R>0$. Hence $u(x,t)\le C(n,p)R^{-2/(p-1)}$ and $u(x,t)=0$.

Quittner~\cite[Theorem~1]{quittner} proved the parabolic Liouville theorem in 2021 for the full range $1<p<p_S(n)$, using the similarity variables of Giga and Kohn~\cite{gk}. For $n\ge3$, $\alpha\ge0$ and $1<p<p_S(n,\alpha)$, Guo, Wang and Yuan~\cite[Theorem~1.1]{gwy} proved that the H\'enon equation
\begin{align*}
    u_t-\Delta u=|x|^\alpha u^p\quad\text{in }\R^n\times\R,\qquad p_S(n,\alpha)=\frac{n+2+2\alpha}{n-2},
\end{align*}
has no nontrivial nonnegative classical solution.

In this paper, we consider the following parabolic Lane--Emden system
\begin{equation}\label{eq:parabolic}
    \left\{\begin{aligned}
        u_t-\Delta u&=v^p,\\
        v_t-\Delta v&=u^q
    \end{aligned}\right.
    \qquad (x,t)\in\R^n\times\R,\quad n\ge1,\quad p,q>0.
\end{equation}
A classical solution in an open set $O\subset\R^n\times\R$ is a pair $(u,v)$ with $u,v\in C^{2,1}_{\mathrm{loc}}(O)$ satisfying both equations pointwise in $O$. By a positive solution we mean one with $u,v>0$ in $O$. A positive stationary solution of \eqref{eq:parabolic} satisfies
\begin{equation}\label{eq:elliptic}
    \left\{\begin{aligned}
        -\Delta u&=v^p,\\
        -\Delta v&=u^q
    \end{aligned}\right.
    \qquad u,v>0\quad\text{in }\R^n.
\end{equation}
According to the elliptic Lane--Emden conjecture, \eqref{eq:elliptic} has no solution if
\begin{equation}\label{eq:subcritical}
    \frac{1}{p+1}+\frac{1}{q+1}>\frac{n-2}{n}.
\end{equation}
For $n\le2$, \eqref{eq:subcritical} holds for all $p,q>0$. For $n\ge3$, the curve $1/(p+1)+1/(q+1)=(n-2)/n$ is the critical Sobolev hyperbola. Its intersection with $p=q$ is $p=q=p_S(n)$.

For $p,q>1$ satisfying \eqref{eq:subcritical}, Mitidieri~\cite{mitidieri} proved the nonexistence of positive radial solutions by a Rellich identity. For general positive solutions, de Figueiredo and Felmer~\cite{ff} proved nonexistence for $n\ge3$ and $0<p,q\le p_S(n)$ with at least one strict inequality. For $n=3$, Serrin and Zou~\cite{serrinzou} proved nonexistence for solutions of polynomial growth at infinity. Pol\'a\v{c}ik, Quittner and Souplet~\cite{pqsell} proved the result without this assumption for $p,q>1$. For $n=4$, Souplet~\cite{souplet} proved nonexistence by combining a pointwise comparison of the two components with Sobolev estimates on spheres. For a unified statement in dimensions $n\le4$, see \cite[Theorem~4.2]{soupletsurvey}.

For $n\ge5$, Li, Li and Wei~\cite{liliewei} proved nonexistence when $p,q\ge1$ and $1/(p+1)+1/(q+1)\ge1-2/n+4/n^2$. For the full subcritical range with $n\ge3$ and $p,q>0$, see the preprint \cite[Corollary~1.2]{ellref}. On the critical hyperbola, Guo, Hu, Peng and Yuan~\cite[Theorem~1.1]{ghpy} proved that, up to translation and scaling, the radial ground state with $u(0)=1$ is the unique positive solution.

Quittner~\cite{quittner,qgrad} considered parabolic systems with homogeneous nonlinearities and gradient structure. Since $\partial_v(v^p)=pv^{p-1}\not\equiv qu^{q-1}=\partial_u(u^q)$ on $(0,\infty)^2$ for $pq>1$, the right-hand side of \eqref{eq:parabolic} is not a gradient in $(u,v)$. According to the parabolic Lane--Emden conjecture, \eqref{eq:parabolic} has no positive classical solution in $\R^n\times\R$ if $pq>1$ and \eqref{eq:subcritical} holds \cite[after Theorem~1.5]{nnp}. The scaling exponents of \eqref{eq:parabolic} are
\begin{equation}\label{eq:scaling-exponents}
    \alpha=\frac{2(p+1)}{pq-1},\qquad \beta=\frac{2(q+1)}{pq-1}.
\end{equation}
Nonexistence was known for $\max\{\alpha,\beta\}\ge n$ and in a neighborhood of each point $(p,p)$ with $1<p<p_S(n)$ \cite[(3.8)--(3.9)]{qsnew}. Ng\^o, Nguyen and Phan~\cite[Theorem~1.5]{nnp} proved that, for $0<p\le q$ and $pq>1$, any positive solution in $\R^n\times\R$ satisfies
\begin{equation}\label{eq:comparison}
    \frac{u^{q+1}}{q+1}\le\frac{v^{p+1}}{p+1}.
\end{equation}
For $p=q>1$, \eqref{eq:comparison} holds for both $(u,v)$ and $(v,u)$, so $u=v$.

\subsection{Main results and applications}\label{sec:results}
Our main result is the following.
\begin{theorem}\label{thm:main}
Let $n\ge1$ and $p,q>0$. Assume that
\begin{align*}
    pq>1,\qquad \min\{p,q\}\le2,\qquad \frac1{p+1}+\frac1{q+1}>\frac{n-2}{n}.
\end{align*}
Then \eqref{eq:parabolic} has no positive classical solution in $\R^n\times\R$.
\end{theorem}

\begin{corollary}\label{cor:classification}
Let $n\ge6$ and $p,q>0$. System \eqref{eq:parabolic} has no positive classical solution in $\R^n\times\R$ if and only if $pq\ne1$ and \eqref{eq:subcritical} holds.
\end{corollary}

\begin{remark}\label{rem:sharp}
For $n\ge6$, condition \eqref{eq:subcritical} implies $\min\{p,q\}<2$, since $p,q\ge2$ implies $1/(p+1)+1/(q+1)\le2/3\le(n-2)/n$. Both conditions in Corollary~\ref{cor:classification} are sharp. For $pq=1$, let $\lambda=p^{-1/(p+1)}$. A positive solution of \eqref{eq:parabolic} in $\R^n\times\R$ is
\begin{equation}\label{eq:explicit}
    u(x,t)=e^{p\lambda t},\qquad v(x,t)=\lambda^{-1}e^{\lambda t}.
\end{equation}

If $pq<1$, then $1/(p+1)+1/(q+1)>1$, and nonexistence holds for all $n\ge1$. Assume that $(u,v)$ is a positive solution in $\R^n\times\R$. Fix $\tau<t$ and choose nontrivial nonnegative smooth initial data of compact support below $(u,v)(\cdot,\tau)$. By iteration with the Dirichlet heat kernel on $B_R(0)$ and then letting $R\to\infty$, we obtain the minimal solution of the Cauchy problem for these data. It is bounded above by $(u,v)$ and by the global solution of \cite[Theorem~1]{ehblow}, which is bounded on finite time intervals. The estimate of Escobedo and Herrero~\cite[Lemma~2, (2.5a)]{ehunique} then yields
\begin{align*}
    u(x,t)\ge c_{p,q}(t-\tau)^{(p+1)/(1-pq)} .
\end{align*}
The constant $c_{p,q}>0$ is independent of the data and of $\tau$. For fixed $(x,t)$, this is impossible as $\tau\to-\infty$.

If $n\ge3$ and $1/(p+1)+1/(q+1)\le(n-2)/n$, the positive radial solutions of \eqref{eq:elliptic} are stationary solutions of \eqref{eq:parabolic} \cite[Theorem~1.4(i)]{bg}.
\end{remark}

\begin{corollary}\label{cor:decay}
Let $n,p,q$ be as in Theorem~\ref{thm:main}. Let $\Omega$ be a domain in $\R^n$, $-\infty\le\tau<T\le\infty$, and let $\alpha,\beta$ be as in \eqref{eq:scaling-exponents}.
\begin{itemize}
\item[\textup{(i)}] Any positive classical solution of \eqref{eq:parabolic} in $\Omega\times(\tau,T)$ satisfies
\begin{equation}\label{eq:local-decay}
    \begin{aligned}
        u(x,t)&\le C\bigl((t-\tau)^{-\alpha/2}+(T-t)^{-\alpha/2}+\dist(x,\partial\Omega)^{-\alpha}\bigr),\\
        v(x,t)&\le C\bigl((t-\tau)^{-\beta/2}+(T-t)^{-\beta/2}+\dist(x,\partial\Omega)^{-\beta}\bigr),
    \end{aligned}
\end{equation}
where $C=C(n,p,q)$ and $\dist(x,\varnothing)=\infty$.
\item[\textup{(ii)}] Let $(u,v)$ be a nonnegative classical solution of \eqref{eq:parabolic} in $\Omega\times(\tau,T)$, where $\Omega=\R^n$ or $\Omega$ is uniformly $C^2$. If $\Omega\ne\R^n$, assume homogeneous Neumann boundary conditions, with $u,v,\nabla u,\nabla v$ continuous up to $\partial\Omega\times(\tau,T)$, or homogeneous Dirichlet boundary conditions, with $p,q\ge1$ and $u,v$ continuous up to $\partial\Omega\times(\tau,T)$. Then
\begin{equation}\label{eq:boundary-decay}
    \begin{aligned}
        \|u(\cdot,t)\|_{L^\infty(\Omega)} &\le C\bigl(1+(t-\tau)^{-\alpha/2}+(T-t)^{-\alpha/2}\bigr),\\
        \|v(\cdot,t)\|_{L^\infty(\Omega)} &\le C\bigl(1+(t-\tau)^{-\beta/2}+(T-t)^{-\beta/2}\bigr).
    \end{aligned}
\end{equation}
Here $C$ depends only on $n,p,q$ and, if $\partial\Omega\ne\varnothing$, on the uniform radius and the $C^2$ bound for the local graphs of $\partial\Omega$. By \eqref{eq:boundary-decay}, blowup at a finite $T$ is of type~I, also on nonconvex domains. For $\Omega=\R^n$ or $\Omega=\R^n_+:=\{x\in\R^n:x_n>0\}$, \eqref{eq:boundary-decay} holds without the term $1$, with $C=C(n,p,q)$. In particular, global solutions on $(0,\infty)$ in these domains satisfy
\begin{align*}
    \|u(\cdot,t)\|_{L^\infty(\Omega)}\le Ct^{-\alpha/2},\qquad \|v(\cdot,t)\|_{L^\infty(\Omega)}\le Ct^{-\beta/2}\qquad(t>0).
\end{align*}
\end{itemize}
\end{corollary}

\subsection{Outline of the proof}\label{sec:outline}
The main difficulty in applying the energy method to \eqref{eq:parabolic} is that the product of the two time derivatives may change sign. In Section~\ref{sec:identity}, we modify the energy by means of a suitable convex function. We show that the corresponding dissipation is nonnegative and vanishes identically if and only if the solution is stationary (see Theorem~\ref{thm:energy}).

As in Quittner~\cite{quittner}, we use the elliptic Liouville theorem to exclude nontrivial stationary limits of rescaled solutions. By compactness, this gives a positive lower bound for the integral of the dissipation on a fixed cylinder for normalized solutions (see Lemma~\ref{lem:dissipation}). For $\min\{p,q\}<2$, we use the local integral estimates in Section~\ref{sec:subtwo} to obtain a uniform upper bound for the integral of the dissipation on the unit cylinder. Under \eqref{eq:subcritical}, this contradicts the lower bound by scaling.

For $\min\{p,q\}=2$, the quadratic form in the energy identity degenerates and the above argument no longer applies. In Section~\ref{sec:two}, we first reduce the problem to bounded solutions by rescaling. We then use the backward heat kernel to show that the dissipation vanishes identically, which again contradicts the elliptic Liouville theorem.

\section{An energy identity for the Lane--Emden system}\label{sec:identity}

In this section, we derive an energy identity for \eqref{eq:parabolic} and give the estimates needed in the proof of Theorem~\ref{thm:main}. By symmetry, we may assume $0<p\le q$. Throughout this section, $pq>1$ and $p\le2$.

Let $(u,v)$ be a positive classical solution of \eqref{eq:parabolic} in an open set $O\subset\R^n\times\R$. Multiplying the first equation in \eqref{eq:parabolic} by $v_t$ and the second one by $u_t$, and adding the two equalities, we obtain
\begin{align}\label{Energy-identity}
    \partial_t\left(\nabla u\cdot\nabla v-\frac{u^{q+1}}{q+1} -\frac{v^{p+1}}{p+1}\right) =\Div(u_t\nabla v+v_t\nabla u)-2u_tv_t .
\end{align}
Here the difficulty is that $u_tv_t$ may change sign. On the other hand, if $u_t\equiv0$, then $v^p=-\Delta u$, which implies $v_t\equiv0$. Thus, in order to prove that a solution in $\R^n\times\R$ is stationary, it suffices to show that $u_t\equiv0$.

We first eliminate $v_t$ from the above identity. From the first equation in \eqref{eq:parabolic}, we have
\begin{align*}
    \nabla u\cdot\nabla v=\Div(v\nabla u)-v\Delta u =\Div(v\nabla u)-vu_t+v^{p+1}.
\end{align*}
Substituting the above equality into \eqref{Energy-identity} and using $\partial_t(v\nabla u)=v_t\nabla u+v\nabla u_t$, we get
\begin{equation}\label{eq:uncorrected-energy}
    \begin{aligned}
        \partial_t\left(-vu_t+\frac p{p+1}v^{p+1}-\frac{u^{q+1}}{q+1}\right) &=\Div(u_t\nabla v-v\nabla u_t)-2u_tv_t\\
        &=-\Delta(vu_t)+2\Div(u_t\nabla v)-2u_tv_t\\
        &=-\Delta(vu_t)+2\nabla u_t\cdot\nabla v-2u^qu_t ,
    \end{aligned}
\end{equation}
where we have used $v_t-\Delta v=u^q$ in the last equality.

Recall from \eqref{eq:scaling-exponents} that $\alpha+2=p\beta$. Thus, $u_t$ and $v^p$ have the same scaling. Set
\begin{align*}
    a=\frac{u_t}{v^p}.
\end{align*}
Then $-vu_t=-v^{p+1}a$, and the last two terms in \eqref{eq:uncorrected-energy} can be written as
\begin{align*}
    2\nabla u_t\cdot\nabla v-2u^qu_t =2v^p\nabla a\cdot\nabla v+2pa v^{p-1}|\nabla v|^2-2a u^qv^p .
\end{align*}
In order to estimate the mixed term $\nabla a\cdot\nabla v$, we need a term involving $|\nabla a|^2$. Write $L=\partial_t-\Delta$. Since
\begin{align*}
    L(k(a))=k'(a)La-k''(a)|\nabla a|^2,
\end{align*}
we are led to add $v^{p+1}k(a)$ to the energy. Here $k$ is a convex function to be determined later, and the power $p+1$ is chosen so that $v^{p+1}k(a)$ and $vu_t$ have the same scaling.

More precisely, for $k\in C^2(\R)$, define
\begin{align*}
    F=v^{p+1}k(a)-vu_t,\qquad E=F+\frac p{p+1}v^{p+1}-\frac{u^{q+1}}{q+1}.
\end{align*}
By \eqref{eq:uncorrected-energy} and the definitions of $E$ and $F$, we have
\begin{equation}\label{eq:corrected-energy}
    \begin{aligned}
        \partial_tE-\Delta F &=\partial_t\left(-vu_t+\frac p{p+1}v^{p+1}-\frac{u^{q+1}}{q+1}\right) +\Delta(vu_t)+L(v^{p+1}k(a))\\
        &=2\nabla u_t\cdot\nabla v-2u^qu_t+L(v^{p+1}k(a)).
    \end{aligned}
\end{equation}
We next write the right-hand side as the sum of a divergence, a multiple of $u^qv^p$ and a quadratic form in $v\nabla a$ and $\nabla v$.

\begin{lemma}\label{lem:energy}
Let $a,E,F$ be defined as above. With $k,k',k''$ evaluated at $a$, define
\begin{equation}\label{eq:energy-coefficients}
    H(a)=2a+p(a-1)k'-(p+1)k,\qquad J=pv^pk'\nabla v .
\end{equation}
For the gradient terms, let
\begin{equation}\label{eq:matrix}
    A(a)=\begin{pmatrix}
        k'' & k'-1+\tfrac p2k''\\[2pt]
        k'-1+\tfrac p2k'' & p(ak'-H(a))
    \end{pmatrix}.
\end{equation}
Then any positive classical solution of \eqref{eq:parabolic} satisfies
\begin{equation}\label{eq:energy}
    \partial_tE-\Delta F+D=\Div J,\qquad D=u^qv^pH(a)+v^{p-1}A(a)[v\nabla a,\nabla v],
\end{equation}
where $A[X,Y]=A_{11}|X|^2+2A_{12}X\cdot Y+A_{22}|Y|^2$ for $X,Y\in\R^n$.
\end{lemma}
\begin{proof}
Since $u,v>0$ in $O$, both $u$ and $v$ have a positive lower bound on every compact subset of $O$. In particular, $v^p,u^q$ belong to $C_{\mathrm{loc}}^{\gamma,\gamma/2}(O)$ for $0<\gamma<1$, even when $0<p<1$. By the interior Schauder estimates \cite[Chapter~IV]{lsu}, $u,v\in C_{\mathrm{loc}}^{2+\gamma,1+\gamma/2}(O)$. Applying the same estimates to \eqref{eq:parabolic} again, we obtain $u,v\in C_{\mathrm{loc}}^{4+\gamma,2+\gamma/2}(O)$. This justifies the differentiations above and in the following computations.

We first compute $L(v^pk(a))$. In order to eliminate $La$, we use the equality $av^p=u_t$. By direct computation, we have
\begin{align*}
    L(v^pk(a))&=kL(v^p)+v^pk'La-2k'\nabla(v^p)\cdot\nabla a -v^pk''|\nabla a|^2,\\
    L(u_t)&=aL(v^p)+v^pLa-2\nabla(v^p)\cdot\nabla a.
\end{align*}
Multiplying the second equality by $k'$ and subtracting it from the first one, we obtain
\begin{align*}
    L(v^pk(a))=k'L(u_t)+(k-ak')L(v^p)-v^pk''|\nabla a|^2.
\end{align*}
Since $L(u_t)=pv^{p-1}v_t$ and $L(v^p)=pv^{p-1}u^q-p(p-1)v^{p-2}|\nabla v|^2$, it follows that
\begin{equation}\label{eq:correction-expansion}
    \begin{aligned}
        L(v^{p+1}k(a)) &=vL(v^pk(a))+v^pkLv-2\nabla v\cdot\nabla(v^pk(a))\\
        &=pv^pk'v_t+\big[(p+1)k-pak'\big]u^qv^p-v^{p+1}k''|\nabla a|^2\\
        &\quad -2v^pk'\nabla a\cdot\nabla v +pv^{p-1}\big[(p-1)ak'-(p+1)k\big]|\nabla v|^2.
    \end{aligned}
\end{equation}
Next, using the second equation in \eqref{eq:parabolic}, we get
\begin{equation}\label{eq:flux-expansion}
    \begin{aligned}
        pv^pk'v_t &=pv^pk'u^q+\Div(pv^pk'\nabla v)-\nabla(pv^pk')\cdot\nabla v\\
        &=pv^pk'u^q+\Div J-pv^pk''\nabla a\cdot\nabla v -p^2v^{p-1}k'|\nabla v|^2.
    \end{aligned}
\end{equation}
Substituting \eqref{eq:flux-expansion} into \eqref{eq:correction-expansion} and using \eqref{eq:corrected-energy} together with $\nabla u_t=v^p\nabla a+pa v^{p-1}\nabla v$, we obtain
\begin{align*}
    \Div J-\partial_t E+\Delta F &=\big[2a+p(a-1)k'-(p+1)k\big]u^qv^p\\
    &\quad +v^{p+1}k''|\nabla a|^2+2v^p\left(k'-1+\tfrac p2 k''\right) \nabla a\cdot\nabla v\\
    &\quad +pv^{p-1}\big[pk'-(p-1)ak'+(p+1)k-2a\big]|\nabla v|^2\\
    &=u^qv^pH(a)+v^{p-1}A(a)[v\nabla a,\nabla v],
\end{align*}
where in the last equality we have used
\begin{align*}
    pk'-(p-1)ak'+(p+1)k-2a&=ak'-\bigl[2a+p(a-1)k'-(p+1)k\bigr]\\
    &=ak'-H(a).
\end{align*}
This proves \eqref{eq:energy}.
\end{proof}

By \eqref{eq:energy}, we have $D\ge0$ provided that $H(a)\ge0$ and $A(a)$ is nonnegative definite for all $a\in\R$. We next prove that, for a suitable choice of $k=k_p$ in Lemma~\ref{lem:energy}, both conditions hold and $H(a)>0$ for $a\ne0$. Moreover, for $0<p<2$, we obtain the following estimates for $E$, $F$ and $J$.

\begin{theorem}\label{thm:energy}
Let $0<p\le q$, $pq>1$ and $p\le2$. Set $s=1+1/p$ and $c=2-p$. In Lemma~\ref{lem:energy}, take $k=k_p$, where
\begin{equation}\label{eq:k-definition}
    k_p(a)=\begin{cases}
        a+\dfrac{(1-2a)^s-1}{2s},&0<p<1,\quad a\le0,\\[5pt]
        a-\dfrac p2(1-e^{-2a/p}),&0<p<1,\quad a>0,\\[5pt]
        \dfrac32a^2-a-(1-a)\log(1-a),&p=1,\quad a\le0,\\[5pt]
        a^2-\dfrac{a^3}6,&p=1,\quad 0<a\le1,\\[5pt]
        a^2+\dfrac a2-a\log a-\dfrac23,&p=1,\quad a>1,\\[5pt]
        \dfrac{2}{sc^2}\bigl[(1+c|a|)^s-1-sc|a|\bigr],&1<p<2,\quad a\in\R,\\[5pt]
        \dfrac{a^2}2,&p=2,\quad a\in\R.
    \end{cases}
\end{equation}
Then $k\in C^2(\R)$, $k(0)=k'(0)=0$ and $k''>0$. Let $S(a)=A_{22}(a)-A_{12}(a)^2/k''(a)$. We have $H(0)=S(0)=0$ and
\begin{align*}
    H(a)>0,\qquad S(a)\ge0\qquad\text{for }a\ne0.
\end{align*}
In particular, the dissipation in \eqref{eq:energy} satisfies
\begin{equation}\label{eq:reaction}
    D\ge u^qv^pH(a)+v^{p-1}S(a)|\nabla v|^2\ge0.
\end{equation}
Moreover, $D\equiv0$ in $O$ if and only if $u_t\equiv v_t\equiv0$ in $O$.

If $0<p<2$, then $S(a)>0$ for $a\ne0$, $0\le k(a)\le C_p(1+|a|^s)$ and
\begin{equation}\label{eq:flux}
    \begin{aligned}
        |E|+|F|&\le C_p\bigl(u^{q+1}+v^{p+1}+|u_t|^s\bigr),\\
        |J|^2&\le C_p\bigl(v^{p+1}+|u_t|^s\bigr)D,
    \end{aligned}
\end{equation}
where $C_p>0$ depends only on $p$. If $p=2$, then $S\equiv0$ and
\begin{equation}\label{eq:endpoint-form}
    H(a)=\frac{a^2}2,\qquad A(a)[X,Y]=|X+aY|^2,\qquad J=2u_t\nabla v.
\end{equation}
\end{theorem}
\begin{proof}
By \eqref{eq:k-definition}, the one-sided values of $k$, $k'$ and $k''$ at $a=0$ agree and are $0$, $0$ and $2/p$, respectively. For $p=1$, the corresponding values at $a=1$ are $5/6$, $3/2$ and $1$. Thus $k\in C^2(\R)$. Differentiating \eqref{eq:k-definition}, we have
\begin{equation}\label{eq:k-second}
    k''(a)=\begin{cases}
        \dfrac2p(1-2a)^{1/p-1},&0<p<1,\quad a\le0,\\[4pt]
        \dfrac2p e^{-2a/p},&0<p<1,\quad a>0,\\[4pt]
        3-(1-a)^{-1},&p=1,\quad a\le0,\\[2pt]
        2-a,&p=1,\quad 0<a\le1,\\[2pt]
        2-a^{-1},&p=1,\quad a>1,\\[2pt]
        \dfrac2p\bigl(1+(2-p)|a|\bigr)^{1/p-1},&1<p\le2,\quad a\in\R.
    \end{cases}
\end{equation}
In particular, $k''>0$. Completing the square in \eqref{eq:matrix}, we obtain
\begin{equation}\label{eq:square}
    A[X,Y]=k''\left|X+\frac{A_{12}}{k''}Y\right|^2+S(a)|Y|^2,\qquad S(a)=\frac{\det A(a)}{k''(a)}.
\end{equation}
Since $k(0)=k'(0)=0$ and $k''(0)=2/p$, it follows from \eqref{eq:energy-coefficients} and \eqref{eq:matrix} that $H(0)=A_{12}(0)=A_{22}(0)=0$. Hence $S(0)=0$. For $p=2$, substituting $k(a)=a^2/2$ into \eqref{eq:energy-coefficients} and \eqref{eq:matrix} gives \eqref{eq:endpoint-form} and $S\equiv0$.

Let $0<p<2$. In the following, $C_p$ and $c_p$ denote positive constants depending only on $p$ and may vary from line to line. By \eqref{eq:k-second}, $0<k''(a)\le C_p(1+|a|)^{1/p-1}$. Integrating twice, we get
\begin{align*}
    0\le k(a)\le C_p(1+|a|^s).
\end{align*}
Since $v^{p+1}|a|^s=|u_t|^s$, the first estimate in \eqref{eq:flux} follows from the definitions of $E$ and $F$. To prove the second one, we shall show that, for $a\ne0$,
\begin{equation}\label{eq:scalar-bounds}
    H(a)>0,\qquad S(a)>0,\qquad |k'(a)|^2\le C_p(1+|a|^s)S(a).
\end{equation}

\medskip
\noindent\textit{Case 1. $0<p<1$.} For $a<0$, let $z=(1-2a)^{1/p}>1$. By \eqref{eq:k-definition}, we have
\begin{align*}
    k'=1-z,\qquad k=a+\frac{p}{2(p+1)}(z^{p+1}-1),\qquad A_{12}=z^{1-p}-z.
\end{align*}
Using these equalities in \eqref{eq:energy-coefficients}, \eqref{eq:matrix} and \eqref{eq:square}, we obtain
\begin{align*}
    H&=\frac12\bigl[p(z-1)-(z^p-1)\bigr],\\
    S&=\frac p2\bigl[p+(1-p)z-z^{1-p}\bigr]=\frac{p(1-p)}2\int_1^z(1-r^{-p})\dd r.
\end{align*}
The strict concavity of $r^p$ gives $H>0$. Moreover, for $1\le r\le z$,
\begin{align*}
    1-r^{-p}=p\int_1^r\tau^{-p-1}\dd\tau\ge p\int_1^r\tau^{-2}\dd\tau=p\frac{r-1}r\ge p\frac{r-1}z.
\end{align*}
Consequently,
\begin{align*}
    S\ge\frac{p^2(1-p)}{4z}(z-1)^2=\frac{p^2(1-p)}{4z}|k'|^2>0.
\end{align*}
Since $z\le C_p(1+|a|^s)$, this proves \eqref{eq:scalar-bounds} for $a<0$.

For $a>0$, let $x=2a/p$. Then $k'=1-e^{-x}$, $k=a-\frac p2(1-e^{-x})$ and $A_{12}=0$. Hence
\begin{align*}
    H&=\frac p2\bigl[x-(1-p)+(1-p-px)e^{-x}\bigr]=\frac p2\int_0^x(1-e^{-y}+py e^{-y})\dd y>0,\\
    S&=A_{22}=\frac{p^2(1-p)}2\bigl[1-(1+x)e^{-x}\bigr]=\frac{p^2(1-p)}2\int_0^x ye^{-y}\dd y.
\end{align*}
Using $y\ge1-e^{-y}$ for $y\ge0$, we get
\begin{align*}
    S\ge\frac{p^2(1-p)}2\int_0^x(1-e^{-y})e^{-y}\dd y=\frac{p^2(1-p)}4|k'|^2>0.
\end{align*}
Thus \eqref{eq:scalar-bounds} holds also for $a>0$.

\medskip
\noindent\textit{Case 2. $p=1$.} In this case, by \eqref{eq:energy-coefficients} and \eqref{eq:square}, we have
\begin{align*}
    H=2a+(a-1)k'-2k,\qquad S=2k-2a+1-\frac{k''}4-\frac{(k'-1)^2}{k''}.
\end{align*}
Differentiating, we obtain, for $a\ne1$,
\begin{equation}\label{eq:hs-derivatives}
    H''=(a-1)k''',\qquad S'=\frac{k'''}{(k'')^2}\left(k'-1+\frac{k''}2\right)\left(k'-1-\frac{k''}2\right).
\end{equation}
By \eqref{eq:k-second}, $1\le k''\le3$, $|k'''|\le1$ and $k'''$ has the sign of $a-1$ for $a\ne1$. Thus $H''>0$ on both sides of $1$. Since $H'$ is continuous and $H(0)=H'(0)=0$, we have $H(a)>0$ for $a\ne0$.

To determine the sign of $S'$, let $B_\pm=k'-1\pm k''/2$. We have $B_\pm'\ge1/2$ for $a\ne1$ and
\begin{align*}
    B_+(0)=0,\qquad B_-(1)=\int_0^1(2-r)\dd r-1-\frac12=0.
\end{align*}
Since $B_+$ and $B_-$ are continuous, they have the signs of $a$ and $a-1$, respectively. By \eqref{eq:hs-derivatives}, $aS'(a)>0$ for $a\notin\{0,1\}$. In particular, $S(a)>0$ for $a\ne0$. For $|a|\le1/2$, we have
\begin{align*}
    |k'''(a)|\ge\frac49,\qquad |B_+(a)|\ge\frac{|a|}2,\qquad |B_-(a)|\ge\frac14.
\end{align*}
Using \eqref{eq:hs-derivatives} again, we get $|S'(a)|\ge c_1|a|$ for $|a|\le1/2$. Integrating from $0$ to $a$ and using the monotonicity of $S$ on each side of zero, we obtain $S(a)\ge \frac{c_1}8\min\{a^2,1\}$ for all $a\in\R$. Since $|k'(a)|\le3|a|$ and $s=2$, this proves \eqref{eq:scalar-bounds}.

\medskip
\noindent\textit{Case 3. $1<p<2$.} Recall that $c=2-p$. For $a\ne0$, put $\varepsilon=a/|a|$ and $z=(1+c|a|)^{1/p}$. Then $a=\varepsilon(z^p-1)/c$ and $z>1$. By \eqref{eq:k-definition}, we have
\begin{equation}\label{eq:k-superlinear}
    \begin{aligned}
        k''&=\frac2p z^{1-p},\qquad k'=\frac{2\varepsilon}c(z-1),\\
        k&=\frac{2p}{(p+1)c^2}\left[z^{p+1}-1-\frac{p+1}p(z^p-1)\right].
    \end{aligned}
\end{equation}
By direct computation,
\begin{align*}
    pak'-(p+1)k&=\frac2{c^2}\bigl[z^p-1-p(z-1)\bigr],\\
    2a-pk'&=\frac{2\varepsilon}c\bigl[z^p-1-p(z-1)\bigr].
\end{align*}
Adding these two equalities, we get
\begin{equation}\label{eq:superlinear-h}
    H=\frac{2(1+\varepsilon c)}{c^2}\bigl[z^p-1-p(z-1)\bigr]>0,
\end{equation}
where we have used $1+\varepsilon c\ge1-c=p-1>0$ and the strict convexity of $z^p$.

It remains to estimate $S=\det A/k''$. Put $B(z)=1-z^{1-p}$, so that $A_{12}=k'-B(z)$. From \eqref{eq:k-superlinear}, we have
\begin{align*}
    pk''ak'-(k')^2&=\frac4{c^2}(z-1)\bigl[z^{1-p}(z^p-1)-(z-1)\bigr]\\
    &=\frac4{c^2}(z-1)B(z).
\end{align*}
Using this equality and \eqref{eq:superlinear-h}, we obtain
\begin{equation}\label{eq:determinant}
    \begin{aligned}
        \det A&=pk''ak'-(k')^2+2k'B(z)-pk''H-B(z)^2\\
        &=\frac{4(1+\varepsilon c)}{c^2}F_p(z)-B(z)^2,
    \end{aligned}
\end{equation}
where
\begin{align*}
    F_p(z)&=(z-1)B(z)-z^{1-p}\bigl[z^p-1-p(z-1)\bigr]\\
    &=(p-1)z^{2-p}+(2-p)z^{1-p}-1.
\end{align*}
Since $1<p<2$, integrating $r^{-2}\le r^{-p}\le1$ over $[1,z]$ gives
\begin{equation}\label{eq:power-comparison}
    \frac{z-1}z\le\frac{B(z)}{p-1}\le z-1.
\end{equation}
It follows from the second inequality in \eqref{eq:power-comparison} that
\begin{align*}
    F_p'(z)=(p-1)c z^{-p}(z-1)\ge c z^{-p}B(z)=\frac{c}{2(p-1)}\frac{\mathrm d}{\mathrm dz}B(z)^2.
\end{align*}
Since $F_p(1)=B(1)=0$, we have $F_p(z)\ge c B(z)^2/(2(p-1))$. Substituting this estimate into \eqref{eq:determinant} and recalling that $1+\varepsilon c\ge p-1$, we obtain
\begin{align*}
    \det A\ge\left(\frac{2(1+\varepsilon c)}{c(p-1)}-1\right)B(z)^2\ge\frac p{2-p}B(z)^2>0.
\end{align*}
In particular, $S\ge c_p B(z)^2$ since $k''\le2/p$. By the first inequality in \eqref{eq:power-comparison} and \eqref{eq:k-superlinear},
\begin{align*}
    |k'|^2=\frac4{c^2}(z-1)^2\le C_pz^2B(z)^2\le C_p(1+|a|^s)S(a),
\end{align*}
where the last inequality follows from $z^2=(1+c|a|)^{2/p}$ and $2/p<s$. This proves \eqref{eq:scalar-bounds}.

\medskip
\noindent By \eqref{eq:energy} and \eqref{eq:square}, the nonnegativity of $H$ and $S$ gives \eqref{eq:reaction} for all $0<p\le2$. If $D\equiv0$ in $O$, then $H(a)\equiv0$ since $u,v>0$. Thus $u_t\equiv0$, and $pv^{p-1}v_t=L(u_t)\equiv0$ gives $v_t\equiv0$. Conversely, if $u_t\equiv v_t\equiv0$, then $a\equiv0$ and \eqref{eq:energy} gives $D\equiv0$.

Finally, let $0<p<2$. Since $k'(0)=0$, the last inequality in \eqref{eq:scalar-bounds} also holds at $a=0$. By \eqref{eq:energy-coefficients} and \eqref{eq:reaction}, we have
\begin{align*}
    |J|^2&=p^2v^{p+1}|k'(a)|^2v^{p-1}|\nabla v|^2\\
    &\le C_pv^{p+1}(1+|a|^s)\,v^{p-1}S(a)|\nabla v|^2\\
    &\le C_p\bigl(v^{p+1}+|u_t|^s\bigr)D.
\end{align*}
This proves \eqref{eq:flux} and completes the proof.
\end{proof}

\begin{remark}
Let $p>2$. There is no $k\in C^2$ with $k(0)=k'(0)=0$ such that $H(a)\ge0$ and $A(a)$ is nonnegative definite for all $a$ in a neighborhood of zero. Suppose on the contrary that such a function exists. Since $H(0)=0$ and $H\ge0$, we have $H'(0)=2-pk''(0)=0$. By the definitions of $H$ and $A$, for $a>0$ sufficiently small,
\begin{align*}
    a\left(\frac{H(a)}{a^2}\right)'
    &=\frac{2}{pa^2}A(a)\left[-\frac{pa}{2},1\right]
      +\frac p2 k''(a)-\frac{k'(a)}a\\
    &\ge\frac p2 k''(a)-\frac{k'(a)}a .
\end{align*}
Since
\begin{align*}
    \lim_{a\to0^+}\left(\frac p2 k''(a)-\frac{k'(a)}a\right)=1-\frac2p>0,
\end{align*}
integration gives, for some $c>0$ and $a_0>0$,
\begin{align*}
    0\le\frac{H(a)}{a^2}\le\frac{H(a_0)}{a_0^2}-c\log\frac{a_0}{a}
    \qquad(0<a<a_0),
\end{align*}
which is a contradiction.
\end{remark}

\section{Nonexistence for \texorpdfstring{$\min\{p,q\}<2$}{min(p,q) < 2}}\label{sec:subtwo}
In this section, we prove Theorem~\ref{thm:main} for $\min\{p,q\}<2$. We first use the elliptic Liouville theorem to give a lower bound for the integral of $D$ for a class of normalized solutions. From this lower bound, we derive a local integral estimate for $u^{q+1}+v^{p+1}$, which will also be used in Section~\ref{sec:two}.

Throughout this section and Section~\ref{sec:two}, we assume that $0<p\le q$, $pq>1$, $p\le2$ and that \eqref{eq:subcritical} holds. We take $k=k_p$ as in \eqref{eq:k-definition}. By Theorem~\ref{thm:energy}, $D\ge u^qv^pH(a)\ge0$ and $H(a)=0$ if and only if $a=0$. In the following, $C$ denotes a positive constant depending only on $n,p,q$, unless otherwise stated, and may vary from line to line.

Let $P=(x_0,t_0)\in\R^n\times\R$. For the covering argument below, it is convenient to use cubes in the space variables. Write $|x|_\infty=\max_{1\le i\le n}|x_i|$, and denote by $|x|$ the Euclidean norm and by $B_R(x_0)$ the Euclidean ball of radius $R$ centered at $x_0$. With the parabolic distance
\begin{align*}
    d((x,t),(y,\tau))=\max\{|x-y|_\infty,|t-\tau|^{1/2}\},
\end{align*}
the ball of radius $R$ centered at $P$ is given by
\begin{align*}
    Q_R(P)=(x_0+(-R,R)^n)\times(t_0-R^2,t_0+R^2),\qquad Q_R=Q_R(0,0).
\end{align*}
For a cylinder $Q$, let $|Q|$ denote its measure and write $\langle f\rangle_Q=|Q|^{-1}\iint_Q f(x,t)\dd x\dd t$. In particular, $|Q_R|=2^{n+1}R^{n+2}$.

Recall the scaling exponents $\alpha,\beta$ in \eqref{eq:scaling-exponents}. For $\lambda>0$, define
\begin{equation}\label{eq:scaling}
    \begin{aligned}
        u_{\lambda,P}(y,\sigma)&=\lambda^\alpha u(x_0+\lambda y,t_0+\lambda^2\sigma),\\
        v_{\lambda,P}(y,\sigma)&=\lambda^\beta v(x_0+\lambda y,t_0+\lambda^2\sigma).
    \end{aligned}
\end{equation}
Since $\alpha+2=p\beta$ and $\beta+2=q\alpha$, it follows that
\begin{align*}
    (\partial_\sigma-\Delta_y)u_{\lambda,P} &=\lambda^{\alpha+2}(u_t-\Delta u)=\lambda^{p\beta}v^p=v_{\lambda,P}^p,\\
    (\partial_\sigma-\Delta_y)v_{\lambda,P} &=\lambda^{\beta+2}(v_t-\Delta v)=\lambda^{q\alpha}u^q=u_{\lambda,P}^q,
\end{align*}
where $u,v$ and their derivatives are evaluated at $(x_0+\lambda y,t_0+\lambda^2\sigma)$. Hence $(u_{\lambda,P},v_{\lambda,P})$ is a solution of \eqref{eq:parabolic} in $Q_r$ whenever $(u,v)$ is a solution in $Q_{\lambda r}(P)$.

We first compute how the terms in \eqref{eq:energy} scale. Let $s=1+1/p$. The three terms $u^{q+1}$, $v^{p+1}$ and $|u_t|^s$ have the same scaling exponent, which we denote by $\kappa$. More precisely, let
\begin{equation}\label{eq:exponents}
    \alpha=\frac{2(p+1)}{pq-1},\qquad \beta=\frac{2(q+1)}{pq-1},\qquad s=1+\frac1p,\qquad \kappa=\frac{2(p+1)(q+1)}{pq-1}.
\end{equation}
By direct computation, we have
\begin{gather}
    (q+1)\alpha=(p+1)\beta=(\alpha+2)s=\alpha+\beta+2=\kappa,\label{eq:balance}\\[2pt]
    \frac1{p+1}+\frac1{q+1}-\frac{n-2}{n} =\frac2n-\frac{pq-1}{(p+1)(q+1)}=\frac{2(\kappa-n)}{n\kappa}.\label{eq:subcriticality}
\end{gather}
In particular, the subcritical condition \eqref{eq:subcritical} is equivalent to $\kappa>n$.

In order to normalize the two components simultaneously, we introduce
\begin{align*}
    M=u^{1/\alpha}+v^{1/\beta},\qquad M_{\lambda,P}=u_{\lambda,P}^{1/\alpha}+v_{\lambda,P}^{1/\beta}.
\end{align*}
Since $\kappa>1$, by \eqref{eq:balance} we obtain
\begin{equation}\label{eq:moment}
    u^{q+1}+v^{p+1}=(u^{1/\alpha})^\kappa+(v^{1/\beta})^\kappa\le M^\kappa .
\end{equation}
Moreover, it follows from \eqref{eq:scaling} that
\begin{equation}\label{eq:point-scaling}
    M_{\lambda,P}(y,\sigma)=\lambda M(x_0+\lambda y,t_0+\lambda^2\sigma).
\end{equation}
Thus, taking $\lambda=1/M(P)$, we have $M_{\lambda,P}(0,0)=1$.

Next, let $D_{\lambda,P}=D[u_{\lambda,P},v_{\lambda,P}]$. Since
\begin{align*}
    \frac{\partial_\sigma u_{\lambda,P}}{v_{\lambda,P}^p} =\lambda^{\alpha+2-p\beta}\frac{u_t}{v^p}=\frac{u_t}{v^p},
\end{align*}
the coefficients $H$ and $A$ in \eqref{eq:energy} are invariant under the above scaling. The first term in $D$ has exponent $q\alpha+p\beta$. For the second term, both $v\nabla a$ and $\nabla v$ have exponent $\beta+1$. Since
\begin{align*}
    q\alpha+p\beta=\alpha+\beta+4=\kappa+2,\qquad (p-1)\beta+2(\beta+1)=(p+1)\beta+2=\kappa+2,
\end{align*}
we obtain
\begin{align*}
    D_{\lambda,P}(y,\sigma)=\lambda^{\kappa+2} D(x_0+\lambda y,t_0+\lambda^2\sigma).
\end{align*}
Making the change of variables $x=x_0+\lambda y$, $t=t_0+\lambda^2\sigma$, we get
\begin{equation}\label{eq:dissipation-scaling}
    \iint_{Q_r}D_{\lambda,P}=\lambda^{\kappa-n}\iint_{Q_{\lambda r}(P)}D .
\end{equation}

Our next result gives a lower bound for the integral of $D$ for normalized solutions. Recall that, under \eqref{eq:subcritical}, the elliptic Liouville theorem implies that
\begin{equation}\label{eq:elliptic-liouville}
    \text{System \eqref{eq:elliptic} has no bounded positive classical solution.}
\end{equation}
For $n\le4$, see \cite[Theorem~4.2]{soupletsurvey}. For $n\ge5$ and $\max\{\alpha,\beta\}>n-3$, this follows from Souplet~\cite[Theorem~2]{souplet}. For the full subcritical range, see \cite[Corollary~1.2]{ellref}.

\begin{lemma}\label{lem:dissipation}
There exist $L_0\ge2$ and $c_0>0$, depending only on $n,p,q$, such that for every positive solution of \eqref{eq:parabolic} in $Q_{L_0}$ satisfying
\begin{align*}
    M(0,0)=1,\qquad \sup_{Q_{L_0}}M\le2,
\end{align*}
it holds that
\begin{align*}
    \iint_{Q_{L_0}} D \ge c_0 .
\end{align*}
\end{lemma}
\begin{proof}
Suppose on the contrary that there exists a sequence of positive solutions $(u_j,v_j)$ of \eqref{eq:parabolic} in $Q_j$ such that
\begin{equation}\label{eq:vanishing-dissipation}
    M_j(0,0)=1,\qquad \sup_{Q_j}M_j\le2,\qquad \iint_{Q_j}D_j \to 0 \qquad\text{as }j\to+\infty,
\end{equation}
where $M_j=u_j^{1/\alpha}+v_j^{1/\beta}$ and $D_j=D[u_j,v_j]$. In particular, $0<u_j\le2^\alpha$ and $0<v_j\le2^\beta$ in $Q_j$.

We first show that, up to a subsequence, $(u_j,v_j)$ converges to a bounded positive solution in $\R^n\times\R$. Recall the following interior estimate for the heat equation. Let $1<h<\infty$ and suppose that $Lw=f$ in a neighborhood of $\overline{Q_R}$. Then, it holds that
\begin{equation}\label{eq:interior}
    \iint_{Q_r}(|w_t|^h+|\nabla^2w|^h) \le C(n,h)\iint_{Q_R}\bigl(|f|^h+(R-r)^{-2h}|w|^h\bigr) \qquad(0<r<R),
\end{equation}
where $|\nabla^2w|^2=\sum_{i,j=1}^n|\partial_{x_ix_j}w|^2$. Indeed, let $\delta=(R-r)/4$ and cover $Q_r$ by cylinders $Q_\delta(P_i)$ such that $Q_{2\delta}(P_i)\subset Q_R$ have bounded overlap. We apply the interior $L^h$ estimate in \cite[Theorem~6]{wangcz} after scaling each $Q_{2\delta}(P_i)$ to $Q_2$, and obtain
\begin{align*}
    \iint_{Q_\delta(P_i)}(|w_t|^h+|\nabla^2w|^h) \le C(n,h) \iint_{Q_{2\delta}(P_i)} \bigl( |f|^h + \delta^{-2h} |w|^h \bigr).
\end{align*}
Next, we sum the above inequality up with respect to $i$, which will give \eqref{eq:interior}.

Then, fix $T>0$, $h>n+2$ and $0<\gamma<1-(n+2)/h$. Applying \eqref{eq:interior} to $u_j,v_j$ on $Q_{T+1}\subset Q_{T+2}$ and using the interpolation inequality, we obtain a uniform bound for $u_j,v_j$ in $W_h^{2,1}(Q_{T+1})$ for $j>T+2$, where $W_h^{2,1}$ denotes the space of functions $w$ such that $w,w_t,\nabla w,\nabla^2w\in L^h$. By the parabolic Sobolev embedding, we have
\begin{align*}
    \sup_{j>T+2}\|(u_j,v_j)\|_{C^{\gamma,\gamma/2}(Q_{T+1})}<\infty .
\end{align*}
When $0<p<1$, we use $|b^p-c^p|\le|b-c|^p$ for $b,c\ge0$, since we do not have a uniform positive lower bound for $v_j$. For $m\ge1$, the function $z\mapsto z^m$ is Lipschitz on bounded intervals of $[0,\infty)$. Thus, letting $\mu=\gamma\min\{1,p\}$ and recalling that $q>1$, we get
\begin{align*}
    \sup_{j>T+2}\|(v_j^p,u_j^q)\|_{C^{\mu,\mu/2}(Q_{T+1})}<\infty .
\end{align*}
It follows from the interior Schauder estimates \cite[Chapter~IV]{lsu} that
\begin{align*}
    \sup_{j>T+2}\|(u_j,v_j)\|_{C^{2+\mu,1+\mu/2}(Q_T)}<\infty .
\end{align*}
Since $T$ is arbitrary, by a diagonal argument we obtain, up to a subsequence,
\begin{equation}\label{eq:compactness}
    (u_j,v_j) \to (u,v) \ \ \text{in }C^{2,1}_{\mathrm{loc}}(\R^n\times\R)^2, \ \  0 \le M \le 2, \ \  M(0,0)=1 .
\end{equation}
In particular, $(u,v)$ is a nontrivial nonnegative solution of \eqref{eq:parabolic} in $\R^n\times\R$.

We claim that $u,v>0$ in $\R^n\times\R$. In fact, for this claim we only need that $(u,v)$ is a bounded nonnegative solution with $(u,v)\not\equiv(0,0)$. Suppose on the contrary that $u(x_0,t_0)=0$. Since $Lu=v^p\ge0$, the strong maximum principle implies that $u\equiv0$ for $t\le t_0$. Hence $v^p=Lu=0$ for $t<t_0$ and, by continuity, $v(\cdot,t_0)=0$. The same conclusion holds if $v(x_0,t_0)=0$. Besides, $u=v=0$ holds for $t>t_0$. Indeed, let
\begin{align*}
    \Gamma_h(y) = (4\pi h)^{-n/2}e^{-|y|^2/(4h)},\qquad S_hf(x)=\int_{\R^n}\Gamma_h(x-y)f(y)\dd y\qquad(h>0).
\end{align*}
For a time-dependent function $f$, we write $S_hf(t)(x)=S_h[f(\cdot,t)](x)$. Integrals in $x$ without a domain are over $\R^n$, and we denote $\|u\|_{L^\infty(\R^n\times\R)}$ by $\|u\|_\infty$. Since $pq>1$, we may choose $\delta>0$ sufficiently small such that $\delta^{p+1}\|u\|_\infty^{pq-1}<1$. For $t_0\le t\le t_0+\delta$, using the heat kernel representation, we have
\begin{align*}
    u(t)=\int_{t_0}^t S_{t-s}[v^p(s)]\dd s,\qquad v(t)=\int_{t_0}^t S_{t-s}[u^q(s)]\dd s .
\end{align*}
Taking the supremum over $\R^n\times[t_0,t_0+\delta]$ on both sides, we obtain
\begin{align*}
    \sup u\le\delta(\sup v)^p,\qquad \sup v\le\delta(\sup u)^q .
\end{align*}
Combining the above two inequalities, we get
\begin{align*}
    \sup u\le\delta^{p+1}(\sup u)^{pq} \le\delta^{p+1}\|u\|_\infty^{pq-1}\sup u .
\end{align*}
Since $ \delta^{p+1} \|u\|_\infty^{pq-1} < 1 $, we obtain $u=v=0$ on $\R^n\times[t_0,t_0+\delta]$. Repeating the above argument on intervals of length $\delta$, we conclude that $u=v=0$ for all $t\ge t_0$. However, this contradicts $ ( u, v ) \not\equiv (0,0) $. Hence, $ u,v > 0 $.

We now show that $ u_t \equiv 0 $. Observe that $D_j$ contains the term $\nabla(\partial_t u_j/v_j^p)$, whose convergence does not follow directly from \eqref{eq:compactness}. By \eqref{eq:reaction}, it suffices to pass to the limit in $u_j^qv_j^pH(\partial_t u_j/v_j^p)$. Indeed, for every fixed $T>0$, we have $\min_{\overline{Q_T}}v>0$. Hence, by \eqref{eq:compactness},
\begin{align*}
    \frac{\partial_t u_j}{v_j^p} \to \frac{u_t}{v^p} \qquad\text{uniformly on }\overline{Q_T}.
\end{align*}
Consequently, by \eqref{eq:reaction} and \eqref{eq:vanishing-dissipation},
\begin{align*}
    0\le\iint_{Q_T}u^qv^pH(u_t/v^p) &=\lim_{j\to\infty}\iint_{Q_T}u_j^qv_j^pH(\partial_t u_j/v_j^p)\\
    &\le\lim_{j\to\infty}\iint_{Q_j}D_j=0 .
\end{align*}
Since $u,v>0$ and $T$ is arbitrary, we have $H(u_t/v^p)\equiv0$. By Theorem~\ref{thm:energy}, $u_t\equiv0$. Thus $v^p=-\Delta u$ is also independent of $t$, and $(u,v)$ is a bounded positive solution of \eqref{eq:elliptic}. This contradicts \eqref{eq:elliptic-liouville}.
\end{proof}

We now apply Lemma~\ref{lem:dissipation} to a positive solution of \eqref{eq:parabolic} in an open set $O\subset\R^n\times\R$. For any $P\in O$, taking $\lambda=1/M(P)$ in \eqref{eq:scaling} gives $M_{\lambda,P}(0,0)=1$. In order to apply Lemma~\ref{lem:dissipation}, we also need $\sup_{Q_{L_0}}M_{\lambda,P}\le2$. For this purpose, we use the doubling lemma to choose a point near $P$ at which both conditions hold after rescaling.

More precisely, let $L_*>0$ and suppose that $\Omega=Q_{3L_*/M(P)}(P)\subset O$. By the definition of $\Omega$, we have
\begin{align*}
    M(P)\dist_d(P,\Omega^c)=3L_*>2L_*,\qquad \dist_d(P,E)=\inf_{Z\in E}d(P,Z).
\end{align*}
Applying Lemma~\ref{lem:doubling} in Appendix~\ref{app:doubling}, we obtain a point $P_*\in\Omega$ such that
\begin{equation}\label{eq:doubling}
    \begin{gathered}
        M(P_*)\ge M(P),\ \  Q_{L_*/M(P_*)}(P_*)\subset\Omega, \ \ \sup_{Q_{L_*/M(P_*)}(P_*)}M\le2M(P_*).
    \end{gathered}
\end{equation}
Let $\lambda=1/M(P_*)$. By \eqref{eq:point-scaling}, we have
\begin{align*}
    M_{\lambda,P_*}(0,0)=1,\qquad \sup_{Q_{L_*}}M_{\lambda,P_*} =\lambda\sup_{Q_{\lambda L_*}(P_*)}M\le2 .
\end{align*}

In particular, if $(u,v)$ is a positive solution in $\R^n\times\R$, we can take $L_*=j$, $j=1,2,\ldots$. Denote the corresponding points by $P_j$ and let $\lambda_j=1/M(P_j)$. Applying the compactness argument in the proof of Lemma~\ref{lem:dissipation} to $(u_{\lambda_j,P_j},v_{\lambda_j,P_j})$, we obtain a bounded positive solution $(u_\infty,v_\infty)$ in $\R^n\times\R$ satisfying
\begin{align*}
    u_\infty (0,0)^{1/\alpha} + v_\infty(0,0)^{1/\beta} = 1, \ \ \sup_{\R^n\times\R} \bigl(u_\infty^{1/\alpha} + v_\infty^{1/\beta}\bigr) \le2 .
\end{align*}
We shall use this fact in Section~\ref{sec:two}.

For a local solution we take $L_*=L_0$. It follows from Lemma~\ref{lem:dissipation} and \eqref{eq:dissipation-scaling} that
\begin{align*}
    c_0 \le \iint_{Q_{L_0}}D_{\lambda,P_*} =M(P_*)^{n-\kappa} \iint_{Q_{L_0/M(P_*)}(P_*)}D .
\end{align*}
Since $D\ge0$ and $\kappa>n$, using \eqref{eq:doubling} we get
\begin{equation}\label{eq:local-lower}
    \iint_{Q_{3L_0/M(P)}(P)} D \ge c_0 M(P_*)^{\kappa-n}\ge c_0 M(P)^{\kappa-n},
\end{equation}
provided that $Q_{3L_0/M(P)}(P)\subset O$.

Our next result gives a local integral estimate of $M^\kappa$ in terms of $D$. To this end, we first estimate the measure of the set where $M>\lambda$ by using \eqref{eq:local-lower}.

\begin{proposition}\label{prop:local}
Let $1\le r<R\le2$ and suppose that $(u,v)$ is a positive solution of \eqref{eq:parabolic} in a neighborhood of $\overline{Q_R}$. Set
\begin{align*}
    W(\rho)=\iint_{Q_\rho}D\quad(0<\rho\le R),\qquad C_0=4L_0+2,\qquad \theta=\frac{\kappa}{\kappa+2}.
\end{align*}
Then, for some $C=C(n,p,q)>0$, it holds that
\begin{align}
    |\{M>\lambda\}\cap Q_r|&\le C\lambda^{-(\kappa+2)}W(R), \qquad \lambda\ge C_0/(R-r),\label{eq:level-set}
\end{align}
and
\begin{align}
    \iint_{Q_r} M^\kappa&\le C\big[(R-r)^{-\kappa}+W(R)^\theta\big].\label{eq:local-moment}
\end{align}
\end{proposition}

\begin{proof}
We first prove \eqref{eq:level-set}. Let 
\begin{align*}
    E_\lambda=\{P\in Q_r:M(P)>\lambda\}, \ \ \lambda \ge \frac{C_0}{R-r}.
\end{align*}
By \eqref{eq:local-lower}, we know that at each point of $E_\lambda$, there is a cylinder centered at this point with radius $3L_0/\lambda$, on which the integral of $D$ has a lower bound. To apply this estimate with bounded overlap, we divide $\R^n\times\R$ into disjoint rectangles of side length $1/\lambda$ in the space variables and $1/\lambda^2$ in the time variable. More precisely, for $(m,j)\in\Z^n\times\Z$, set
\begin{align*}
    H_{m,j}=\lambda^{-1}(m+[0,1)^n)\times\lambda^{-2}(j+[0,1)).
\end{align*}
Let $\mathcal H_\lambda$ denote the collection of those $H_{m,j}$ which intersect $E_\lambda$. Since $E_\lambda$ is bounded, $\mathcal H_\lambda$ is finite. Moreover, we have
\begin{equation}\label{eq:cover-measure}
    |E_\lambda|\le\sum_{H\in\mathcal H_\lambda}|H| =\lambda^{-(n+2)}\#\mathcal H_\lambda .
\end{equation}
It remains to estimate the number of such rectangles.

For each $H\in\mathcal H_\lambda$, choose $P_H=(x_H,t_H)\in H\cap E_\lambda$. Since $M(P_H)>\lambda$ and $3L_0/\lambda<R-r$, we have
\begin{align*}
    Q_{3L_0/M(P_H)}(P_H)\subset Q_{3L_0/\lambda}(P_H)\subset Q_R .
\end{align*}
By \eqref{eq:local-lower}, we obtain
\begin{align*}
    \iint_{Q_{3L_0/\lambda}(P_H)}D\ge c_0M(P_H)^{\kappa-n} \ge c_0\lambda^{\kappa-n}.
\end{align*}
To sum the above inequality over $H$, we claim that the number of cylinders $Q_{3L_0/\lambda}(P_H)$ containing any fixed point $Z=(y,\sigma)$ is bounded by a constant independent of $\lambda$. Indeed, if $Z\in Q_{3L_0/\lambda}(P_H)$, then for any $(\xi,\tau)\in H$,
\begin{align*}
    |\xi-y|_\infty &\le|\xi-x_H|_\infty+|x_H-y|_\infty<(1+3L_0)/\lambda,\\
    |\tau-\sigma| &\le|\tau-t_H|+|t_H-\sigma|<(1+9L_0^2)/\lambda^2 .
\end{align*}
Denote the number of these cylinders by $N(Z)$. Since the corresponding rectangles $H$ are pairwise disjoint, the above inequalities imply
\begin{align*}
    N(Z)\lambda^{-(n+2)} \le \left(\frac{6L_0+2}{\lambda}\right)^n \frac{18L_0^2+2}{\lambda^2}.
\end{align*}
Hence $N(Z)\le(6L_0+2)^n(18L_0^2+2)$. It follows that
\begin{align*}
    c_0\lambda^{\kappa-n}\#\mathcal H_\lambda &\le\sum_{H\in\mathcal H_\lambda}\iint_{Q_{3L_0/\lambda}(P_H)}D\\
    &=\iint_{Q_R}N(Z)D(Z)\dd Z\le C(n,L_0)W(R).
\end{align*}
Combining this estimate with \eqref{eq:cover-measure}, we get
\begin{align*}
    |E_\lambda|\le C\lambda^{-(n+2)}\lambda^{n-\kappa}W(R) =C\lambda^{-(\kappa+2)}W(R),
\end{align*}
which proves \eqref{eq:level-set}.

Next, we prove \eqref{eq:local-moment}. For $\Lambda\ge C_0/(R-r)$, using $|E_\lambda|\le|Q_r|$ for $0<\lambda<\Lambda$ and \eqref{eq:level-set} for $\lambda\ge\Lambda$, we obtain
\begin{align*}
    \iint_{Q_r}M^\kappa &=\int_0^\infty\kappa\lambda^{\kappa-1}|E_\lambda|\dd\lambda\\
    &\le |Q_r|\Lambda^\kappa+ C\kappa W(R)\int_\Lambda^\infty\lambda^{\kappa-1}\lambda^{-(\kappa+2)} \dd\lambda\\
    &\le C\bigl(\Lambda^\kappa+W(R)\Lambda^{-2}\bigr).
\end{align*}
Here we used $|Q_r|\le|Q_2|$ in the last inequality. In order that $W(R)\Lambda^{-2}\le\Lambda^\kappa$, we take
\begin{align*}
    \Lambda=\max\left\{\frac{C_0}{R-r},\,W(R)^{1/(\kappa+2)}\right\}.
\end{align*}
Then
\begin{align*}
    \iint_{Q_r}M^\kappa\le C\Lambda^\kappa \le C\big[(R-r)^{-\kappa}+W(R)^{\kappa/(\kappa+2)}\big].
\end{align*}
This completes the proof.
\end{proof}

We now assume $0<p<2$. By Proposition~\ref{prop:local}, the integral of $M^\kappa$ over $Q_r$ is controlled by a power of $W(R)$ strictly less than one. On the other hand, the energy identity \eqref{eq:energy} and the estimates in Theorem~\ref{thm:energy} allow us to estimate $W(r)$ in terms of the integral of $M^\kappa$ over $Q_R$. Combining these two estimates, we can now prove Theorem \ref{thm:main} in the case $ 0 < p < 2$.

\begin{proof}[Proof of Theorem~\ref{thm:main} for $0<p<2$]
Suppose $(u,v)$ is a positive solution of \eqref{eq:parabolic} in a neighborhood of $\overline{Q_2}$. We first show that
\begin{equation}\label{eq:unit-dissipation}
    W(1)=\iint_{Q_1}D\le C = C(n,p,q).
\end{equation}
For $1\le r<R\le2$, set $\rho=(r+R)/2$ and choose a smooth cutoff function $\eta\in C_c^\infty(Q_\rho)$ such that $0\le\eta\le1$, $\eta=1$ on $Q_r$ and
\begin{align*}
    |\nabla\eta|\le \frac{C(n)}{R-r},\qquad |\partial_t\eta|+|\Delta\eta|\le\frac{C(n)}{(R-r)^2}.
\end{align*}
Multiplying \eqref{eq:energy} by $\eta^2$ and integrating by parts on $ Q_{\rho} $, we obtain
\begin{equation}\label{eq:tested-energy}
    \iint_{Q_\rho} \eta^2 D = \iint_{Q_\rho} \bigl(E \,\partial_t( \eta^2 ) + F\Delta(\eta^2)-2\eta J\cdot\nabla\eta\bigr).
\end{equation}
From \eqref{eq:flux} and Young's inequality, we have
\begin{align*}
    2|\eta J\cdot\nabla\eta| &\le C_p \eta D^{1/2}(v^{p+1}+|u_t|^s)^{1/2}|\nabla\eta|\\
    &\le \frac{1}{2} \eta^2 D+ C_p(v^{p+1}+|u_t|^s)|\nabla\eta|^2 .
\end{align*}
Inserting the above estimate into \eqref{eq:tested-energy} and using \eqref{eq:flux} again, together with $\Delta(\eta^2) = 2 \eta \Delta \eta + 2|\nabla\eta|^2$, we obtain
\begin{align*}
    \iint_{Q_\rho} \eta^2D \le\frac{1}{2} \iint_{Q_\rho}\eta^2D + \frac{C}{(R-r)^2} \iint_{Q_\rho}(v^{p+1}+u^{q+1}+|u_t|^s).
\end{align*}
Since $\eta=1$ on $Q_r$, we have
\begin{equation}\label{eq:cutoff-bound}
    W(r)\le C(R-r)^{-2} \iint_{Q_\rho}(v^{p+1}+u^{q+1}+|u_t|^s).
\end{equation}

It remains to estimate the integral of $|u_t|^s$. By the choice of $s$, $ps=p+1$ and $q+1-s=(pq-1)/p>0$. Thus $u^s\le1+u^{q+1}$. Applying \eqref{eq:interior} to $Lu=v^p$ with $h=s$, we get
\begin{equation}\label{eq:local-time}
    \begin{aligned}
        \iint_{Q_\rho}|u_t|^s &\le C\iint_{Q_R}\bigl(v^{ps}+(R-\rho)^{-2s}u^s\bigr)\\
        &\le C(R-r)^{-2s}\iint_{Q_R}(1+v^{p+1}+u^{q+1})\\
        &\le C(R-r)^{-2s}\iint_{Q_R}(1+M^\kappa),
    \end{aligned}
\end{equation}
where we used $R-\rho=(R-r)/2\le1/2$ and \eqref{eq:moment} in the last two inequalities. Substituting \eqref{eq:local-time} into \eqref{eq:cutoff-bound}, we obtain
\begin{equation}\label{eq:local-dissipation}
    W(r)\le C(R-r)^{-2-2s}\iint_{Q_R}(1+M^\kappa) \qquad(1\le r<R\le2).
\end{equation}

We apply \eqref{eq:local-dissipation} to $Q_r\subset Q_\rho$ and \eqref{eq:local-moment} to $Q_\rho\subset Q_R$. It follows that
\begin{align*}
    W(r)&\le C(\rho-r)^{-2-2s}\left(|Q_\rho|+\iint_{Q_\rho}M^\kappa\right)\\
    &\le C(\rho-r)^{-2-2s}\big[|Q_\rho|+(R-\rho)^{-\kappa}+W(R)^\theta\big].
\end{align*}
Since $\rho-r=R-\rho=(R-r)/2$ and $|Q_\rho|\le|Q_2|$, we obtain
\begin{equation}\label{eq:absorption}
    W(r)\le C(R-r)^{-(2+2s+\kappa)}\bigl(1+W(R)^\theta\bigr).
\end{equation}
Recall that $0<\theta=\kappa/(\kappa+2)<1$. By Young's inequality, for every $\varepsilon>0$ we have
\begin{align*}
    C(R-r)^{-(2+2s+\kappa)} W(R)^\theta \le\varepsilon W(R)+C_\varepsilon(R-r)^{-\frac{2+2s+\kappa}{1-\theta}}.
\end{align*}
Together with \eqref{eq:absorption} and $R-r\le1$, this gives
\begin{align}\label{iteration}
    W(r)\le\varepsilon W(R)+C_\varepsilon(R-r)^{-\sigma}, \qquad \sigma=\frac{2+2s+\kappa}{1-\theta}.
\end{align}
We then begin to iterate the above inequality. Set $r_j=3/2-2^{-j-1}$ for $j\ge0$. Then $r_0=1$, $r_j \to 3/2$ as $ j \to +\infty$ and $r_{j+1}-r_j=2^{-j-2}$. Taking $r=r_j$, $R=r_{j+1}$ and $\varepsilon=2^{-\sigma-1}$ in \eqref{iteration}, we obtain
\begin{align*}
    \varepsilon^j W(r_j)-\varepsilon^{j+1}W(r_{j+1}) \le C_\varepsilon 2^{2\sigma}(\varepsilon 2^\sigma)^j .
\end{align*}
Summing the above inequality up over $j=0,\ldots,m-1$ on both sides, we obtain
\begin{align}\label{W(1)-bound}
    W(1) \le \varepsilon^m W(r_m) + C_\varepsilon 2^{2\sigma} \sum_{j=0}^{m-1}2^{-j} \le\varepsilon^m W(3/2) + C_\varepsilon 2^{2\sigma+1}.
\end{align}
For the solution $(u,v)$ of \eqref{eq:parabolic}, $D$ is continuous on $\overline{Q_{3/2}}$. Hence $ W(3/2) $ is finite and depends on $(u,v)$. Letting $m\to\infty$ in \eqref{W(1)-bound}, we obtain \eqref{eq:unit-dissipation} with $C$ depending only on $n,p,q$.

Finally, suppose on the contrary that there is a positive solution $(u,v)$ of \eqref{eq:parabolic} in $ \R^n \times \R $. Fix a point $ P \in \R^n \times \R $. For every $ R > 0 $, applying \eqref{eq:unit-dissipation} to $(u_{R,P},v_{R,P})$ and using \eqref{eq:dissipation-scaling}, we obtain
\begin{align*}
    R^{\kappa-n}\iint_{Q_R(P)}D=\iint_{Q_1}D_{R,P}\le C(n,p,q).
\end{align*}
On the other hand, by \eqref{eq:local-lower}, for $R\ge3L_0/M(P)$ we have
\begin{align*}
    0<c_0M(P)^{\kappa-n}\le\iint_{Q_{3L_0/M(P)}(P)}D \le\iint_{Q_R(P)}D\le C(n,p,q)R^{n-\kappa}.
\end{align*}
Since $\kappa>n$, the right-hand side tends to zero as $R\to\infty$, which is a contradiction.
\end{proof}

\section{Nonexistence for \texorpdfstring{$\min\{p,q\}=2$}{min(p,q) = 2}}\label{sec:two}
In this section we complete the proof of Theorem~\ref{thm:main} in the case $p=2$ and $q\ge2$. Recall from \eqref{eq:exponents}--\eqref{eq:subcriticality} that
\begin{equation}\label{eq:endpoint-exponents}
    \alpha=\frac6{2q-1},\qquad \beta=\frac{2(q+1)}{2q-1},\qquad \kappa=3\beta>n,\qquad \frac32\alpha=\kappa-3 .
\end{equation}
Suppose on the contrary that \eqref{eq:parabolic} has a positive solution in $\R^n\times\R$. By \eqref{eq:doubling} and \eqref{eq:compactness}, we may assume that
\begin{align*}
    M(0,0)=1,\qquad \sup_{\R^n\times\R}M\le2 .
\end{align*}
In particular, $M_0:=1+\|u\|_\infty+\|v\|_\infty\le1+2^\alpha+2^\beta$. From the interior estimates as in the proof of Lemma \ref{lem:dissipation}, we obtain
\begin{align*}
    \|\nabla u\|_\infty+\|\nabla v\|_\infty +\|\nabla^2u\|_\infty+\|\nabla^2v\|_\infty +\|u_t\|_\infty+\|v_t\|_\infty\le C(n,q,M_0).
\end{align*}

When $p=2$, Theorem \ref{thm:energy} implies that $S \equiv 0 $, $k(a)=a^2/2$ and
\begin{align*}
    A(a)[v\nabla a,\nabla v]=|v\nabla a+a\nabla v|^2=|\nabla(av)|^2.
\end{align*}
Setting $w=av=u_t/v$ and using $ J = 2 u_t \nabla v $, we have
\begin{align*}
    J - \nabla (v u_t) = u_t \nabla v - v \nabla u_t = -v^2 \nabla w.
\end{align*}
Write $ K = F +  v u_t $ and $ B = E - K $. From the definitions of $E$ and $F$ in Section \ref{sec:identity}, together with \eqref{eq:energy} and \eqref{eq:endpoint-form}, we obtain
\begin{equation}\label{eq:endpoint-density}
    \begin{gathered}
        K=\frac{u_t^2}{2v}, \ \  B=-vu_t+\frac23v^3-\frac{u^{q+1}}{q+1}, \ \ D=v|\nabla w|^2+\frac12u^qw^2 .
    \end{gathered}
\end{equation}
Inserting \eqref{eq:endpoint-density} into \eqref{eq:energy}, we get
\begin{equation}\label{eq:endpoint-energy}
    \begin{gathered}
        LK+\partial_t B+D=-\Div(v^2\nabla w), \ \  |v^2\nabla w|^2=v^4|\nabla w|^2\le v^3D.
    \end{gathered}
\end{equation}
By the argument in Section~\ref{sec:subtwo}, \eqref{eq:dissipation-scaling} and Proposition \ref{prop:local} hold for $D$ in \eqref{eq:endpoint-density}.

We next deal with $K$. Since $v$ may be arbitrarily small, the boundedness of $u_t$ does not imply the boundedness of $K$. Moreover, in order to integrate \eqref{eq:endpoint-energy} using the heat kernel, we need to estimate the integral of $K+B$ at the initial time. For this purpose, we give the following estimates for $u$ and $v$.

\begin{lemma}\label{lem:averages}
Let $(u,v)$ be a bounded positive solution of \eqref{eq:parabolic} in $\R^n\times\R$ with $p=2$ and $q\ge2$. Then, for every $(x,t)\in\R^n\times\R$ and $h>0$, it holds that
\begin{equation}\label{eq:heat-averages}
    S_hu(t)(x)\le4h^{-\alpha/2},\qquad S_hv(t)(x)\le4h^{-\beta/2},
\end{equation}
where $\alpha,\beta$ are defined in \eqref{eq:endpoint-exponents}.
\end{lemma}

\begin{proof}
Fix $x\in\R^n$, $t\in\R$ and $h>0$. Choose a parameter $ \tau $ such that $ 0 \le \tau < 1 $. We apply Duhamel's principle on $[t,t+h\tau]$ and apply $S_{h(1-\tau)}$ to both sides to get
\begin{align*}
    S_{h(1-\tau)}u(t+h\tau) & = S_hu(t)+h\int_0^\tau S_{h(1-s)}[v^2(t+hs)]\dd s,\\
    S_{h(1-\tau)}v(t+h\tau) &=S_hv(t)+h\int_0^\tau S_{h(1-s)}[u^q(t+hs)]\dd s .
\end{align*}
Set
\begin{align*}
    \bar u(\tau)=h^{\alpha/2}S_{h(1-\tau)}u(t+h\tau)(x),\qquad \bar v(\tau)=h^{\beta/2}S_{h(1-\tau)}v(t+h\tau)(x).
\end{align*}
Differentiating the above integral identities and using Jensen's inequality, we obtain
\begin{align*}
    \bar u'(\tau) &=h^{1+\alpha/2}S_{h(1-\tau)}[v^2(t+h\tau)](x)\\
    &\ge h^\beta\bigl(S_{h(1-\tau)}v(t+h\tau)(x)\bigr)^2=\bar v(\tau)^2,\\
    \bar v'(\tau) &=h^{1+\beta/2}S_{h(1-\tau)}[u^q(t+h\tau)](x)\\
    &\ge h^{q\alpha/2}\bigl(S_{h(1-\tau)}u(t+h\tau)(x)\bigr)^q=\bar u(\tau)^q .
\end{align*}
We claim that $\bar u(0)+\bar v(0)\le4$. In fact, we only need to consider the case $\bar u(0)+\bar v(0)\ge2$. Since both functions are increasing, $\max\{\bar u(\tau),\bar v(\tau)\}\ge1$ for $0\le\tau<1$. Hence, using $q\ge2$, we obtain
\begin{align*}
    \bar v^2+\bar u^q\ge\max\{\bar u,\bar v\}^2 \ge\frac14(\bar u+\bar v)^2 .
\end{align*}
Consequently,
\begin{align*}
    \frac1{\bar u(0)+\bar v(0)} &\ge\frac1{\bar u(0)+\bar v(0)}-\frac1{\bar u(\tau)+\bar v(\tau)}\\
    &=\int_0^\tau\frac{\bar u'(s)+\bar v'(s)}{(\bar u(s)+\bar v(s))^2}\dd s \ge\frac{\tau}{4}.
\end{align*}
Letting $\tau\to1^-$, we get the claim, which implies \eqref{eq:heat-averages}.
\end{proof}

We next estimate $u_t$ in terms of $v$. In view of $K=u_t^2/(2v)$, any estimate of the form $|u_t|\le Cv^\sigma$ with $\sigma>1/2$ gives an upper bound for $K$ by a positive power of $v$. We can then apply Lemma~\ref{lem:averages} to estimate $S_hK$.

\begin{lemma}\label{lem:heatenergy}
Under the assumptions of Lemma~\ref{lem:averages}, let $M_0=1+\|u\|_\infty+\|v\|_\infty$ and let $K,B$ be given by \eqref{eq:endpoint-density}. Suppose $0<\nu<1$ and $\nu\le3/(q+1)$. Then
\begin{equation}\label{eq:pointwise}
    |u_t|\le C_\nu v^{(1+\nu)/2},\qquad 0\le K\le C_\nu v^\nu .
\end{equation}
Furthermore, for every $(x,t)\in\R^n\times\R$ and $h>0$, we have
\begin{equation}\label{eq:heat-energy}
    \begin{gathered}
        S_hK(t)(x)\le C_\nu h^{-\beta\nu/2},\qquad S_h|B|(t)(x)\le C(h^{-\alpha/2}+h^{-\beta/2}),\\
        \sup_{x,t}S_h(K+|B|)(t)(x)\le Ch^{-\alpha/2}\qquad(q>2,\ h\ge1),
    \end{gathered}
\end{equation}
where $C_\nu=C(n,q,M_0,\nu)$ and $C=C(n,q,M_0)$.
\end{lemma}

\begin{proof}
Taking $p=2$ in \eqref{eq:comparison}, we have
\begin{equation}\label{eq:endpoint-comparison}
    \frac{u^{q+1}}{q+1}\le\frac{v^3}{3},\qquad u\le\left(\frac{q+1}{3}\right)^{1/(q+1)}v^{3/(q+1)} .
\end{equation}
Since $v\le M_0$ and $\nu\le3/(q+1)$, it follows that $u\le C_\nu v^\nu$. On the other hand, from the second equation in \eqref{eq:parabolic}, we know that
\begin{equation}\label{eq:past-average}
    v(x,t)=S_rv(t-r)(x)+\int_0^r S_\tau[u^q(t-\tau)](x)\dd\tau \ge S_rv(t-r)(x)\qquad(r>0).
\end{equation}
We shall use this inequality to estimate the terms in the representation of $u_t$.

Since $L(u_t)=2vv_t$ and both $u_t$ and $vv_t$ are bounded, applying Duhamel's principle on $[t-h,t]$, we obtain
\begin{align*}
    u_t(t)=S_hu_t(t-h)+\int_0^h S_r[(2vv_t)(t-r)]\dd r .
\end{align*}
By the first equation, $u_t(t-h)=\Delta u(t-h)+v^2(t-h)$. Since $u,\nabla u,\nabla^2u$ are bounded, integrating by parts twice gives $S_h\Delta u=\Delta S_hu$. Therefore,
\begin{equation}\label{eq:duhamel}
    u_t(t)=\Delta S_hu(t-h)+S_h[v^2(t-h)] +\int_0^h S_r[(2vv_t)(t-r)]\dd r .
\end{equation}
By \eqref{eq:past-average}, the last two terms in \eqref{eq:duhamel} satisfy
\begin{equation}\label{eq:duhamel-source}
    \begin{aligned}
        S_h[v^2(t-h)](x) &\le\|v\|_\infty S_hv(t-h)(x)\le\|v\|_\infty v(x,t),\\
        \left|\int_0^h S_r[(2vv_t)(t-r)](x)\dd r\right| &\le2\|v_t\|_\infty\int_0^h S_rv(t-r)(x)\dd r \le2h\|v_t\|_\infty v(x,t).
    \end{aligned}
\end{equation}
We next deal with the first term. By direct computation,
\begin{align*}
    \Delta\Gamma_h(y)=\left(\frac{|y|^2}{4h^2}-\frac n{2h}\right)\Gamma_h(y).
\end{align*}
Using $u\le C_\nu v^\nu$ and applying H\"older's inequality with respect to the measure $\Gamma_h(y)\dd y$, we obtain
\begin{equation}\label{eq:duhamel-laplacian}
    \begin{aligned}
        |\Delta S_hu(t-h)(x)| &\le C_\nu h^{-1}\int_{\R^n}(1+|y|^2/h)\Gamma_h(y)v(x-y,t-h)^\nu\dd y\\
        &\le C_\nu h^{-1} \left(\int_{\R^n}(1+|y|^2/h)^{1/(1-\nu)}\Gamma_h(y)\dd y\right)^{1-\nu} [S_hv(t-h)(x)]^\nu\\
        &\le C_\nu h^{-1}v(x,t)^\nu ,
    \end{aligned}
\end{equation}
where in the last inequality we have used \eqref{eq:past-average}, the change of variables $y=\sqrt h\,z$ and the fact that
\begin{align*}
    \int_{\R^n}(1+|z|^2)^{1/(1-\nu)}\Gamma_1(z)\dd z<\infty .
\end{align*}
Inserting \eqref{eq:duhamel-source} and \eqref{eq:duhamel-laplacian} into \eqref{eq:duhamel}, we get
\begin{align*}
    |u_t(x,t)|\le C_\nu h^{-1}v(x,t)^\nu +\bigl(\|v\|_\infty+2h\|v_t\|_\infty\bigr)v(x,t).
\end{align*}
Since $(u,v)$ is defined for all $t\in\R$, the above estimate holds for every $h>0$. Choosing $h$ such that $h^{-1}v^\nu=hv$, namely $h=v(x,t)^{-(1-\nu)/2}$, we have
\begin{align*}
    h^{-1}v^\nu=hv=v^{(1+\nu)/2},\qquad v\le M_0^{(1-\nu)/2}v^{(1+\nu)/2}.
\end{align*}
This proves the first inequality in \eqref{eq:pointwise}. The second one follows immediately from the definition of $K$.

Finally, since $0<\nu<1$, by Jensen's inequality and Lemma~\ref{lem:averages},
\begin{align*}
    S_hK\le C_\nu S_h(v^\nu)\le C_\nu(S_hv)^\nu\le C_\nu h^{-\beta\nu/2}.
\end{align*}
By \eqref{eq:endpoint-density},
\begin{align*}
    |B|\le\left(\|u_t\|_\infty+\frac23 M_0^2\right)v +\frac{M_0^q}{q+1}u .
\end{align*}
Applying \eqref{eq:heat-averages} again, we obtain the estimate for $S_h|B|$. If $q>2$, we may take $\nu=3/(q+1)<1$. Since $\beta\nu=\alpha\le\beta$, the last inequality in \eqref{eq:heat-energy} follows for $h\ge1$.
\end{proof}

In what follows we fix $\nu=3/(q+1)$ if $q>2$, and any $0<\nu<1$ if $q=2$. For $R>0$, define
\begin{align*}
    \mathcal D(R)=\sup_{P\in\R^n\times\R}\iint_{Q_R(P)}D .
\end{align*}
We first prove that $\mathcal D(R)$ has an upper bound by a cutoff argument similar to the one in Section~\ref{sec:subtwo}. Let $\zeta_0\in C_c^\infty(Q_2)$ satisfy $0\le\zeta_0\le1$ and $\zeta_0=1$ on $Q_1$. For $P=(x_0,t_0)$ and $R\ge1$, set
\begin{align*}
    \zeta(x,t)=\zeta_0\left(\frac{x-x_0}{R},\frac{t-t_0}{R^2}\right), \qquad \phi=\zeta^2 .
\end{align*}
Then $|\phi_t|+|\Delta\phi|+|\nabla\zeta|^2\le CR^{-2}$. Testing \eqref{eq:endpoint-energy} with $\phi$ and integrating on $Q_{2R}(P)$, we obtain
\begin{align*}
    \iint\phi D=\iint\bigl[K(\phi_t+\Delta\phi)+B\phi_t +v^2\nabla w\cdot\nabla\phi\bigr].
\end{align*}
From \eqref{eq:endpoint-energy} and Young's inequality, we obtain
\begin{align*}
    |v^2\nabla w\cdot\nabla\phi| \le2\zeta\sqrt D\,v^{3/2}|\nabla\zeta| \le\tfrac12\zeta^2D+2v^3|\nabla\zeta|^2 .
\end{align*}
Since $\phi=1$ on $Q_R(P)$ and $K+|B|+v^3$ is bounded by \eqref{eq:endpoint-density} and \eqref{eq:pointwise}, it follows that
\begin{equation}\label{eq:rough}
    \mathcal D(R)\le CR^{-2}\sup_P\iint_{Q_{2R}(P)}(K+|B|+v^3) \le CR^n\qquad(R\ge1),
\end{equation}
where $C=C(n,q,M_0,\nu)$.

In order to improve \eqref{eq:rough}, we would like to apply the local integral estimate in Proposition~\ref{prop:local}. However, this estimate does not give a bound for the integral of $K=u_t^2/(2v)$. Recall that $K$ appears in the integral identity above in the form
\begin{align*}
    \iint K(\phi_t+\Delta\phi).
\end{align*}
Since $K\ge0$, this term is nonpositive if $\phi_t+\Delta\phi\le0$. For this purpose, we shall use the backward heat kernel. For the remaining terms, we note that
\begin{align*}
    |vu_t|\le\tfrac13v^3+\tfrac23|u_t|^{3/2},\qquad |B|+v^3\le C\bigl(v^3+u^{q+1}+|u_t|^{3/2}\bigr).
\end{align*}
Thus we introduce
\begin{align*}
    G(R)=\sup_{P\in\R^n\times\R} \langle v^3+u^{q+1}+|u_t|^{3/2}\rangle_{Q_R(P)} .
\end{align*}
The following lemma gives an estimate of $\mathcal D$ in terms of $G$.

\begin{lemma}\label{lem:kernel}
For every $R\ge1$, it holds that
\begin{equation}\label{eq:sum}
    \mathcal D(R)\le C(n)R^n\sum_{i=0}^\infty G(2^{(i+1)/2}R).
\end{equation}
\end{lemma}
\begin{proof}
Fix $P=(x_0,t_0)$. In order that the heat kernel be bounded from below by $c(n)R^{-n}$ on $Q_R(P)$, we take its pole at $(x_0,t_0+4R^2)$. Let
\begin{align*}
    b=t_0+2R^2,\qquad \rho(t)=t_0+4R^2-t .
\end{align*}
Choose a smooth function $\eta$ such that $0\le\eta\le1$, $-CR^{-2}\le\eta'\le0$, $\eta=1$ for $t\le t_0+R^2$ and $\eta=0$ for $t\ge b$. Define
\begin{align*}
    \phi(x,t)=\eta(t)\Gamma_{\rho(t)}(x-x_0),\qquad t\le b .
\end{align*}
For $(x,t)\in Q_R(P)$, we have $\eta(t)=1$, $3R^2\le\rho(t)\le5R^2$ and $|x-x_0|^2\le nR^2$. Hence
\begin{equation}\label{eq:kernel-lower}
    \phi(x,t)\ge(20\pi)^{-n/2}e^{-n/12}R^{-n}\qquad\text{in }Q_R(P).
\end{equation}
In the following, we write $\Gamma_\rho=\Gamma_{\rho(t)}(x-x_0)$. Since $\rho'=-1$ and $\partial_\rho\Gamma_\rho=\Delta\Gamma_\rho$, by direct computation, we have
\begin{align*}
    (\partial_t+\Delta)\phi&=\eta'\Gamma_\rho\le0,\\
    \phi_t&=\left[\eta'+\eta\left(\frac n{2\rho} -\frac{|x-x_0|^2}{4\rho^2}\right)\right]\Gamma_\rho,\\
    \frac{|\nabla\phi|^2}{\phi}&=\eta\frac{|x-x_0|^2}{4\rho^2}\Gamma_\rho \qquad(\eta>0).
\end{align*}
On the support of $\eta'$, $2R^2\le\rho\le3R^2$, so that $|\eta'|\le C/\rho$. Moreover,
\begin{align*}
    \left(1+\frac{|x-x_0|^2}{\rho}\right)\frac{\Gamma_\rho}{\Gamma_{2\rho}} =2^{n/2}\left(1+\frac{|x-x_0|^2}{\rho}\right)e^{-|x-x_0|^2/(8\rho)} \le C(n).
\end{align*}
Combining the above estimates, we obtain
\begin{equation}\label{eq:kernel}
    (\partial_t+\Delta)\phi\le0,\qquad |\phi_t|+\frac{|\nabla\phi|^2}{\phi}\le C(n)\rho^{-1}\Gamma_{2\rho},
\end{equation}
where we define $|\nabla\phi|^2/\phi=0$ on $\{\eta=0\}$.

We next use $\phi$ to estimate the integral of $D$. Fix $a<t_0-R^2$ and let $\chi_N\in C_c^\infty(B_{2N}(x_0))$, $N\ge1$, satisfy
\begin{align*}
    0\le\chi_N\le1,\qquad \chi_N=1\ \text{on }B_N(x_0),\qquad N|\nabla\chi_N|+N^2|\Delta\chi_N|\le C(n).
\end{align*}
Testing \eqref{eq:endpoint-energy} with $\varphi = \phi \chi_N^2$, integrating over $\R^n\times(a,b)$ and using $\varphi(\cdot,b)=0$, we obtain
\begin{equation}\label{eq:cutoff-identity}
    \begin{aligned}
        \int_a^b\!\int\varphi D &=\int_a^b\!\int\bigl[K(\partial_t+\Delta)\varphi+B\varphi_t +v^2\nabla w\cdot\nabla\varphi\bigr]\\
        &\quad+\int_{\R^n}(K+B)(x,a)\varphi(x,a)\dd x .
    \end{aligned}
\end{equation}
By \eqref{eq:kernel} and the fact that $K\ge0$,
\begin{align*}
    K(\partial_t+\Delta)\varphi &=K\chi_N^2(\partial_t+\Delta)\phi +K\phi\Delta(\chi_N^2)+4K\chi_N\nabla\phi\cdot\nabla\chi_N\\
    &\le K\phi\Delta(\chi_N^2)+4K\chi_N\nabla\phi\cdot\nabla\chi_N .
\end{align*}
On the other hand, from \eqref{eq:endpoint-energy} and Young's inequality, we have
\begin{align*}
    |v^2\nabla w\cdot\nabla\varphi| \le\tfrac12\varphi D +Cv^3\left(\chi_N^2\frac{|\nabla\phi|^2}{\phi} +\phi|\nabla\chi_N|^2\right).
\end{align*}
We first let $N\to\infty$ with $a$ fixed. Recall that $\Delta(\chi_N^2)=2|\nabla\chi_N|^2+2\chi_N\Delta\chi_N$. Since $2R^2\le\rho(t)\le\rho(a)$ for $a\le t\le b$ and $|\nabla\phi|\le|x-x_0|\Gamma_\rho/(2\rho)$, the integrals of all the terms containing derivatives of $\chi_N$ are bounded in absolute value by
\begin{equation}\label{eq:tail}
    \begin{aligned}
        &C\int_a^b\!\int_{B_{2N}(x_0)\setminus B_N(x_0)} \left(\frac{K+v^3}{N^2}+\frac{K|x-x_0|}{N\rho}\right)\Gamma_\rho\dd x\dd t\\
        &\qquad\le C_{a,b,R}\int_{|y|\ge N}(1+|y|^2)e^{-|y|^2/(8\rho(a))}\dd y \longrightarrow0\qquad(N\to\infty),
    \end{aligned}
\end{equation}
where we have used the boundedness of $K$ and $v$, and $C_{a,b,R}=C(n,q,M_0,\nu,R,b-a)$ is independent of $N$ and $x_0$. Moreover, by \eqref{eq:kernel},
\begin{align*}
    \int_a^b\!\int_{\R^n}\rho^{-1}\Gamma_{2\rho}\dd x\dd t =\log\frac{\rho(a)}{2R^2}<\infty,\qquad \varphi(x,a)\le\Gamma_{\rho(a)}(x-x_0).
\end{align*}
We absorb $\frac{1}{2} \int_a^b\!\int\varphi D$ into the left-hand side of \eqref{eq:cutoff-identity}. By the boundedness of $K$, $B$, $v$, $u$ and $u_t$, we may apply the dominated convergence theorem to the remaining integrals on the right-hand side, including the one at $t=a$. On the other hand, by Fatou's lemma,
\begin{align*}
    \int_a^b \!\int\phi D\le \liminf_{N\to\infty}\int_a^b\!\int\phi\chi_N^2D .
\end{align*}
Combining the above estimates with \eqref{eq:tail}, we obtain
\begin{equation}\label{eq:finite-past}
    \begin{aligned}
        \frac12\int_a^b\!\int\phi D &\le C(n)\int_a^b\!\int\rho^{-1}\Gamma_{2\rho}(v^3+u^{q+1}+|u_t|^{3/2})\\
        &\quad +S_{\rho(a)}[(K+|B|)(\cdot,a)](x_0).
    \end{aligned}
\end{equation}

We now let $a\to-\infty$ in \eqref{eq:finite-past}. By Lemma~\ref{lem:heatenergy}, since $\rho(a)\ge2R^2\ge1$, we have
\begin{align*}
    0\le S_{\rho(a)}[(K+|B|)(\cdot,a)](x_0)\le
    \begin{cases}
        C\rho(a)^{-\alpha/2},&q>2,\\
        C_\nu\rho(a)^{-\nu},&q=2 ,
    \end{cases}
\end{align*}
where we have used $\alpha=\beta=2$ for $q=2$. In both cases the last term tends to zero as $a\to-\infty$. Thus, by the monotone convergence theorem and \eqref{eq:kernel-lower}, we obtain
\begin{equation}\label{eq:weighted-integral}
    R^{-n}\iint_{Q_R(P)}D\le C(n)\int_{-\infty}^b\!\int \rho^{-1}\Gamma_{2\rho}(x-x_0)(v^3+u^{q+1}+|u_t|^{3/2})\dd x\dd t .
\end{equation}

Finally, we estimate the right-hand side of \eqref{eq:weighted-integral} in terms of $G$. Since $\rho(t)$ ranges from $2R^2$ to $+\infty$, we divide the time interval according to the size of $\rho(t)$. Let
\begin{align*}
    \ell_i=2^{(i+1)/2}R,\qquad I_i=\{t\le b:\ell_i^2\le\rho(t)<2\ell_i^2\},\qquad i=0,1,\ldots .
\end{align*}
For each $i$, we divide $\R^n$ into cubes of side length $\ell_i$,
\begin{align*}
    C_{i,k}=x_0+\ell_i\bigl(k+[-\tfrac12,\tfrac12)^n\bigr),\qquad k\in\Z^n .
\end{align*}
Then $C_{i,k}\times I_i$ form a disjoint partition of $\R^n\times(-\infty,b]$. For $(x,t)\in C_{i,k}\times I_i$, write $x-x_0=\ell_i(k+\xi)$, where $|\xi|\le\sqrt n/2$. Since $|k+\xi|^2\ge|k|^2/2-n/4$, we get
\begin{align*}
    \rho^{-1}\Gamma_{2\rho}(x-x_0) \le C(n)\ell_i^{-n-2}e^{-|k+\xi|^2/16} \le C(n)\ell_i^{-n-2}e^{-|k|^2/32}.
\end{align*}
On the other hand, since $I_i=(t_0+4R^2-2\ell_i^2,t_0+4R^2-\ell_i^2]$, we get
\begin{align*}
    C_{i,k}\times I_i\subset Q_{\ell_i}\bigl(x_0+\ell_i k,t_0+4R^2-\tfrac32\ell_i^2\bigr).
\end{align*}
From the definition of $G$, we know that the integral of $v^3+u^{q+1}+|u_t|^{3/2}$ on $C_{i,k}\times I_i$ is bounded by $|Q_{\ell_i}|G(\ell_i)$. Inserting these estimates into \eqref{eq:weighted-integral} and using Tonelli's theorem, we obtain
\begin{align*}
    R^{-n}\iint_{Q_R(P)}D &\le C(n)\sum_{i=0}^\infty\sum_{k\in\Z^n} \ell_i^{-n-2}e^{-|k|^2/32}|Q_{\ell_i}|G(\ell_i)\\
    &\le C(n)\sum_{i=0}^\infty G(\ell_i),
\end{align*}
where we have used $|Q_{\ell_i}|=2^{n+1}\ell_i^{n+2}$ and $\sum_{k\in\Z^n}e^{-|k|^2/32} =(1+2\sum_{m=1}^\infty e^{-m^2/32})^n<\infty$. Taking the supremum on both sides of the above inequality over $P$, we obtain \eqref{eq:sum}. This completes the proof.
\end{proof}

We are now ready to prove Theorem \ref{thm:main} in the case $p=2$.

\begin{proof}[Proof of Theorem~\ref{thm:main} for $p=2$]
By virtue of Lemma~\ref{lem:kernel}, we need to estimate $G(\ell)$ for large $\ell$. Fix $\ell\ge1$ and $P=(x_0,t_0)$. We apply Proposition~\ref{prop:local} to the rescaled solution $(u_{\ell,P},v_{\ell,P})$ given by \eqref{eq:scaling}. Recall that $\theta=\kappa/(\kappa+2)$. Taking $r=1$ and $R=2$ in \eqref{eq:local-moment}, we obtain
\begin{align*}
    \iint_{Q_1}M_{\ell,P}^\kappa \le C\left[1+\left(\iint_{Q_2}D_{\ell,P}\right)^\theta\right] ,
\end{align*}
where $C=C(n,q)$ is independent of $P$ and $\ell$. By the change of variables $x=x_0+\ell y$, $t=t_0+\ell^2\sigma$, it follows from \eqref{eq:point-scaling} and \eqref{eq:dissipation-scaling} that
\begin{align*}
    \iint_{Q_1}M_{\ell,P}^\kappa &=\ell^{\kappa-n-2}\iint_{Q_\ell(P)}M^\kappa =2^{n+1}\ell^\kappa\langle M^\kappa\rangle_{Q_\ell(P)},\\
    \iint_{Q_2}D_{\ell,P} &=\ell^{\kappa-n}\iint_{Q_{2\ell}(P)}D \le\ell^{\kappa-n}\mathcal D(2\ell).
\end{align*}
Combining the above estimates and taking the supremum over $P$, we get
\begin{equation}\label{eq:rescaled-moment}
    \sup_P\langle M^\kappa\rangle_{Q_\ell(P)} \le C\ell^{-\kappa}\big[1+\big(\ell^{\kappa-n}\mathcal D(2\ell)\big)^\theta\big] .
\end{equation}

By \eqref{eq:moment}, $v^3+u^{q+1}\le M^\kappa$. To estimate the remaining term in $G(\ell)$, we apply \eqref{eq:interior} to $Lu=v^2$ with $h=3/2$. Since $|Q_{2\ell}|=2^{n+2}|Q_\ell|$, we obtain
\begin{align*}
    \langle|u_t|^{3/2}\rangle_{Q_\ell(P)} \le C(n)\langle v^3+\ell^{-3}u^{3/2}\rangle_{Q_{2\ell}(P)} .
\end{align*}
Recall that $u\le M^\alpha$ and $3\alpha/2=\kappa-3>0$. Hence
\begin{align*}
    \ell^{-3}u^{3/2}\le\ell^{-\kappa}(\ell M)^{\kappa-3} \le\ell^{-\kappa}+M^\kappa .
\end{align*}
On the other hand, since $Q_\ell(P)\subset Q_{2\ell}(P)$, we have
\begin{align*}
    \langle v^3+u^{q+1}\rangle_{Q_\ell(P)} \le 2^{n+2}\langle M^\kappa\rangle_{Q_{2\ell}(P)} .
\end{align*}
Combining the above estimates, we get
\begin{align*}
    G(\ell)\le C\ell^{-\kappa} +C\sup_P\langle M^\kappa\rangle_{Q_{2\ell}(P)} .
\end{align*}
Replacing $\ell$ by $2\ell$ in \eqref{eq:rescaled-moment}, we have
\begin{equation}\label{eq:moment-heat}
    G(\ell)\le C\ell^{-\kappa}\big[1+\big((2\ell)^{\kappa-n} \mathcal D(4\ell)\big)^\theta\big],\qquad \ell\ge1 .
\end{equation}

We first prove that the series in \eqref{eq:sum} is convergent. In fact, from \eqref{eq:rough} and \eqref{eq:moment-heat}, we have
\begin{align*}
    G(\ell)&\le C\ell^{-\kappa}\big[1+ \big((2\ell)^{\kappa-n}(4\ell)^n\big)^\theta\big]\\
    &\le C\ell^{-\kappa(1-\theta)} .
\end{align*}
Since $0<\theta<1$, it follows that
\begin{align*}
    \sum_{i=0}^\infty G(2^{(i+1)/2}R) \le CR^{-\kappa(1-\theta)} \sum_{i=0}^\infty 2^{-(i+1)\kappa(1-\theta)/2}<\infty .
\end{align*}
In particular, by \eqref{eq:sum}, $\mathcal D(R)\le CR^{n-\kappa+\theta\kappa}$. Compared with \eqref{eq:rough}, the exponent has decreased from $n$ to $n-\kappa+\theta\kappa$.

We now repeat the above argument. More precisely, we claim that if
\begin{align*}
    \mathcal D(r)\le C_\delta r^{n-\kappa+\delta}\quad\text{for all }r\ge1
\end{align*}
for some $0<\delta\le\kappa$, then the same estimate holds with $\delta$ replaced by $\theta\delta$. Indeed, since $(2\ell)^{\kappa-n}\mathcal D(4\ell)\le C_\delta\ell^\delta$, it follows from \eqref{eq:moment-heat} that
\begin{align*}
    G(\ell)\le C_\delta\ell^{-\kappa+\theta\delta}\qquad(\ell\ge1).
\end{align*}
Note that $\kappa-\theta\delta\ge\kappa(1-\theta)>0$. Inserting the above estimate into \eqref{eq:sum}, we obtain
\begin{align*}
    \mathcal D(R) &\le C_\delta R^n\sum_{i=0}^\infty (2^{(i+1)/2}R)^{-\kappa+\theta\delta}\\
    &\le C_\delta R^{n-\kappa+\theta\delta} \sum_{i=0}^\infty2^{-(i+1)(\kappa-\theta\delta)/2} \le C_{\theta\delta}R^{n-\kappa+\theta\delta}.
\end{align*}
This proves the claim. By \eqref{eq:rough}, we can take $\delta_0=\kappa$. Letting $\delta_{j+1}=\theta\delta_j$, we obtain by induction
\begin{equation}\label{eq:iteration}
    \delta_j=\kappa\theta^j,\qquad \mathcal D(R)\le C_jR^{n-\kappa+\kappa\theta^j} \qquad(j\ge0,\ R\ge1),
\end{equation}
where $C_j=C(n,q,M_0,\nu,j)$.

Finally, since $\kappa>n$ and $0<\theta<1$, we may fix $j$ sufficiently large such that $n-\kappa+\kappa\theta^j<0$. For any $P\in\R^n\times\R$ and $r>0$, taking $R\ge\max\{1,r\}$ in \eqref{eq:iteration}, we obtain
\begin{align*}
    0\le\iint_{Q_r(P)}D\le\mathcal D(R)\le C_jR^{n-\kappa+\kappa\theta^j} \longrightarrow0\qquad\text{as } R\to\infty .
\end{align*}
Therefore, $D\equiv0$. By Theorem~\ref{thm:energy}, $u_t\equiv v_t\equiv0$. Consequently, $(u,v)$ is a bounded positive solution of \eqref{eq:elliptic}, which contradicts \eqref{eq:elliptic-liouville}. This completes the proof.
\end{proof}

Finally, we prove Corollary \ref{cor:decay}.

\begin{proof}[Proof of Corollary \ref{cor:decay}]
Estimate \eqref{eq:local-decay} follows by the doubling argument of \cite[(3.8)--(3.10)]{qsnew} with $u^{1/\alpha}+v^{1/\beta}$ and the rescaling \eqref{eq:scaling}, as in \cite[Theorem~4(ii)]{quittner}. For $n\ge6$ and $pq>1$, condition \eqref{eq:subcritical} is also necessary. If it fails, any of the positive stationary solutions in Remark~\ref{rem:sharp} contradicts \eqref{eq:local-decay} on $\R^n\times\R$.

If \eqref{eq:boundary-decay} fails, rescaling as in \cite[proof of Theorem~4.1]{pqs} yields a bounded nonnegative solution $(u,v)\not\equiv(0,0)$ in $\R^n\times\R$ or $\R^n_+\times\R$. In the first case, $u,v>0$ by the strong maximum principle and the heat kernel representation, contrary to Theorem~\ref{thm:main}. In the half-space with Dirichlet boundary conditions, the strong maximum principle and uniqueness for zero initial data imply $u,v>0$. By the method of moving planes \cite[proof of Theorem~2.3]{psmono}, $\partial_{x_n}u,\partial_{x_n}v\ge0$. This contradicts $u\le Cx_n^{-\alpha}$, $v\le Cx_n^{-\beta}$ from \eqref{eq:local-decay}. For $p=1<q$, the coefficient matrix in Step~3, Case~2 of that proof is $\bigl(\begin{smallmatrix}0&1\\ b&0\end{smallmatrix}\bigr)$, with $0\le b\le\varepsilon^2$ on the set where comparison fails and $\varepsilon\to0^+$. Multiplying the first difference by $\varepsilon$, we obtain the coefficients $\varepsilon$ and $b/\varepsilon\le\varepsilon$, as required for the maximum principle in the strip. The case $q=1<p$ follows by symmetry. In the Neumann case, the homogeneous boundary condition follows by passing to the limit in the weak form of the equations. The even extension in $x_n$ is a weak solution in $\R^n\times\R$. By interior parabolic regularity it is classical, and the first case applies. For $\Omega=\R^n$ or $\R^n_+$, use \eqref{eq:boundary-decay} for the rescaled solution \eqref{eq:scaling} and let $\lambda\to\infty$ to obtain the estimate without the term $1$.
\end{proof}

\appendix
\section{The doubling lemma}\label{app:doubling}
We recall the doubling lemma of Pol\'a\v{c}ik, Quittner and Souplet~\cite[Lemma~5.1]{pqsell}.
\begin{lemma}\label{lem:doubling}
Let $(X,d)$ be a complete metric space, $\Omega\subset X$ an open set, and $M:\Omega\to(0,\infty)$ locally bounded. Write $\dist_d(Z,E)=\inf_{Y\in E}d(Z,Y)$, with $\dist_d(Z,\varnothing)=+\infty$. If $L_*>0$ and $P\in\Omega$ satisfy $M(P)\dist_d(P,X\setminus\Omega)>2L_*$, there exists $P_*\in\Omega$ such that
\begin{align*}
    M(P_*)\ge M(P),\qquad M(P_*)\dist_d(P_*,X\setminus\Omega)>2L_* ,
\end{align*}
and $M(Z)\le2M(P_*)$ whenever $d(Z,P_*)\le L_*/M(P_*)$.
\end{lemma}

\bigskip
\noindent\textbf{Acknowledgments.} Yuxia Guo was supported by the National Natural Science Foundation of China (Grant No.~12271283) and the National Key R\&D Program (2023YFA1010002). Shaolong Peng was supported by the National Natural Science Foundation of China (Grant No.~12401148) and the Beijing Natural Science Foundation (Grant No.~1262014).

\smallskip\noindent\textbf{Statements and Declarations.} The authors declare no competing interests relevant to this work.

\smallskip\noindent\textbf{Data Availability Statement.} No data were generated or analyzed in this study.

\smallskip\noindent\textbf{Use of AI.} The authors used ChatGPT (OpenAI) to discuss research ideas and methods of proof, to help check mathematical arguments and notation. The authors independently verified all mathematical arguments and take full responsibility for the results and the final manuscript.

\end{document}